\documentclass[11pt,a4paper]{article}
\usepackage[T1]{fontenc}
\usepackage[utf8]{inputenc}
\usepackage{lmodern}
\usepackage[margin=29mm]{geometry}
\usepackage{amsmath,amssymb,amsthm,mathtools,mathrsfs}
\usepackage{microtype}
\usepackage{xcolor}
\usepackage{enumitem}
\usepackage[colorlinks=true,linkcolor=blue!55!black,citecolor=blue!55!black,urlcolor=blue!55!black]{hyperref}

\setlist[enumerate]{itemsep=3pt,topsep=5pt}
\numberwithin{equation}{section}
\newtheorem{theorem}{Theorem}
\newtheorem{proposition}{Proposition}
\newtheorem{lemma}{Lemma}
\newtheorem{corollary}{Corollary}
\theoremstyle{remark}
\newtheorem{remark}{Remark}
\newcommand{\R}{\mathbb R}
\newcommand{\dd}{\,\mathrm{d}}
\newcommand{\diver}{\operatorname{div}}
\newcommand{\curl}{\operatorname{curl}}
\newcommand{\tr}{\operatorname{tr}}
\newcommand{\supp}{\operatorname{supp}}
\newcommand{\loc}{\mathrm{loc}}
\newcommand{\Dilation}{\mathscr D}
\newcommand{\Riesz}{\mathscr R}

\begin{document}

\title{Euler--Reynolds Limits and Liouville Criteria for Stationary Navier--Stokes Solutions in $\R^3$}
\author{David Llerena\footnote{Departamento de Matemáticas, Escuela Politécnica Nacional, Quito, Ecuador.\\
Email: henry.llerena@epn.edu.ec}}
\date{}
\maketitle
\begin{abstract}
We study the behavior at infinity of smooth stationary Navier--Stokes solutions $(U,P)$ in $\R^3$ whose velocity vanishes at infinity. Assuming that the Dirichlet integral is finite and that ${\displaystyle 0<\liminf_{R\to\infty}\frac{1}{R}\int_{R<|x|<2R}|U(x)|^3\,\dd x<+\infty}$, we obtain a stationary Euler--Reynolds limit on a fixed annulus for the rescaled velocities $R^{\frac{2}{3}}U(R\,\cdot)$. Under a stronger annular bound, such a limit is also obtained on $\R^3$.

We then investigate under which annular conditions the limiting fields satisfy the stationary Euler equations. Two sets of conditions are considered: one controls $U$ and its curl, while the other combines bounds on $U$ and its angular derivatives with a dilation condition that makes the limit homogeneous. These conditions ensure both the finiteness of the Dirichlet integral and the strong convergence of the rescaled velocities. Inspired by Shvydkoy's cancellation identity for smooth homogeneous Euler fields \cite[Lemma~6.1]{Shvydkoy}, we prove that either set of conditions forces $U\equiv0$, yielding two Liouville criteria. In particular, a uniform annular $L^{\frac{9}{5}}$ bound on the vorticity alone implies $U\equiv0$, without a smallness condition.
\end{abstract}



\section{Introduction}

We study the stationary Navier--Stokes equations
\begin{equation}\label{eq:NS}
-\Delta U+(U\cdot\nabla)U+\nabla P=0,\qquad \diver U=0\quad\text{in }\R^3,
\end{equation}
where the velocity $U$ is smooth, has a square-integrable gradient, and vanishes at infinity:
\begin{equation}\label{eq:basic}
U\in C^\infty(\R^3;\R^3),\qquad \nabla U\in L^2(\R^3),\qquad U(x)\longrightarrow0\quad(|x|\to\infty).
\end{equation}
The classical Liouville problem is whether these assumptions imply $U\equiv0$.

Galdi proved that $U\in L^{\frac{9}{2}}(\R^3)$ implies $U=0$ \cite[Theorem~X.9.5]{Galdi}. Chae and Wolf obtained a logarithmic refinement \cite{ChaeWolf}. Seregin established a criterion assuming $U\in L^6(\R^3)\cap\mathrm{BMO}^{-1}(\R^3)$ \cite{Seregin}. Criteria in Lorentz and Morrey spaces are given in \cite{CJL,Jarrin}. Kozono, Terasawa, and Wakasugi \cite{KTW} obtained criteria involving vorticity decay and a smallness condition in a Lorentz space. Annular criteria were developed by Seregin and Wang \cite{SereginWang}, Tsai \cite{Tsai}, Cho, Neustupa, and Yang \cite{ChoNeustupaYang}, and Cho and Yang \cite{ChoYang}. Chae obtained criteria involving the head pressure \cite{ChaeRelative,Chae2025,Chae2026}.

Our aim is to describe the behavior at infinity of solutions satisfying \eqref{eq:basic} through limits of rescaled solutions and to obtain Liouville criteria from these limits. Our starting point is the local energy equality in Proposition~\ref{prop:localenergy} of the appendix,
\begin{equation}\label{eq:introball}
\Phi(R) =-\int_{B_R}|\nabla U|^2\,\dd x +\int_{\partial B_R} \partial_n\!\left(\frac{|U|^2}{2}\right)\,\dd\sigma,
\end{equation}
where
$$
\Phi(R)=\int_{\partial B_R}QU\cdot n\,\dd\sigma, \qquad Q=P+\frac{|U|^2}{2}.
$$
Here $B_R=\{x\in\R^3:|x|<R\}$, $Q$ is the head pressure \cite{ChaeRelative,Chae2026}, and $n$ is the outward unit normal. The quantity $\Phi(R)$ is the outward flux of $QU$. A related expression appears in Shvydkoy's study of homogeneous Euler flows \cite[Section~6.3]{Shvydkoy}.

As $R\to\infty$, the integral of $|\nabla U|^2$ over $B_R$ tends to
$$
E=\int_{\R^3}|\nabla U|^2\,\dd x,
$$
while the normal derivative term in \eqref{eq:introball} becomes negligible after averaging over the radius. Thus
\begin{equation}\label{eq:introflux}
\frac{1}{R}\int_R^{2R}|\Phi(\rho)+E|\,\dd\rho \longrightarrow0 \qquad(R\to\infty).
\end{equation}
This is a particular case of \eqref{eq:fluxlimit} in Proposition~\ref{prop:limit}. For a nonzero solution, $E>0$, so the averaged value of $\Phi$ tends to $-E<0$.

We therefore introduce a rescaling that preserves this value. For $R>0$, define
\begin{equation}\label{eq:scaling}
Z_R(y)=R^{\frac{2}{3}}U(Ry),\qquad \Pi_R(y)=R^{\frac{4}{3}}P(Ry).
\end{equation}
The change of variables $x=Ry$ gives
\begin{equation}\label{eq:rescaled-flux}
\Phi_R(r):= \int_{\partial B_r} \left(\Pi_R+\frac{|Z_R|^2}{2}\right)Z_R\cdot n\,\dd\sigma =\Phi(Rr),
\end{equation}
and consequently,
$$
\int_1^2|\Phi_R(r)+E|\,\dd r =\frac{1}{R}\int_R^{2R}|\Phi(\rho)+E|\,\dd\rho \longrightarrow0 \qquad(R\to\infty).
$$
The rescaling \eqref{eq:scaling} also transforms \eqref{eq:NS} into
$$
-\nu_R\Delta Z_R+(Z_R\cdot\nabla)Z_R+\nabla\Pi_R=0, \qquad \diver Z_R=0 \quad\text{in }\R^3,
$$
where $\nu_R=R^{-\frac{1}{3}}\to0$ as $R\to\infty$.	The vanishing viscosity suggests the stationary Euler equations as the formal limit.

Set $A=\{y\in\R^3:1<|y|<2\}$ and $A_R=RA$. To control the cubic term in \eqref{eq:rescaled-flux}, we consider
$$
\|Z_R\|_{L^3(A)}^3 =\frac{1}{R}\int_{A_R}|U|^3\,\dd x=:K(R).
$$

Taking $q=\ell=3$ and $\gamma=\frac{2}{3}$ in the annular estimate of Seregin and Wang \cite[Theorem~1.1(i)]{SereginWang} and replacing their outer radius by $2R$ gives
$$
E=\int_{\R^3}|\nabla U|^2\,\dd x\le C\liminf_{R\to\infty}K(R).
$$
In particular, $\displaystyle \liminf_{R\to\infty}K(R)=0$ implies $U=0$, a criterion also obtained by Tsai \cite[Theorem~1.1(a)]{Tsai} with $\delta=0$ and $L=2$.

We therefore focus on the case
\begin{equation}\label{eq:finite-liminf}
0<\liminf_{R\to\infty}K(R)<\infty.
\end{equation}

\begin{remark}[Finite Dirichlet integral]
\label{rem:finite-dirichlet}
The estimate of Seregin and Wang holds for smooth solutions of \eqref{eq:NS} without assuming $\nabla U\in L^2(\R^3)$. Thus finiteness of the limit inferior implies $E<\infty$. We retain the assumption in \eqref{eq:basic} and Theorem~\ref{thm:limits} to preserve the connection with the classical Liouville problem.
\end{remark}

\begin{remark}
Under \eqref{eq:basic}, Proposition~\ref{prop:bound-K} gives $K(R)=o(R^{\frac{1}{2}})$. This estimate allows an infinite limit inferior.
\end{remark}

The upper bound in \eqref{eq:finite-liminf} gives a sequence $R_n\to\infty$ along which $K(R_n)$ remains bounded. Then $Z_n=Z_{R_n}$ is bounded in $L^3(A)$, and the normalized pressures
$$
p_n=\Pi_{R_n}-(\Pi_{R_n})_A,
$$
where $(\Pi_{R_n})_A$ denotes the mean over $A$, are bounded in $L^{\frac{3}{2}}(A)$. Both fields converge weakly along a subsequence. Weak convergence alone does not identify the nonlinear products. 

However, we manage to obtain a uniform $L^1(A)$ bound on
$$
J_n=\left(p_n+\frac{|Z_n|^2}{2}\right)Z_n.
$$
Along a further subsequence, the measures $J_n\,\dd y$ converge weakly-* on $\overline A$. The limiting measure retains the value $-E$ in \eqref{eq:introflux}.

If $K(R)$ is uniformly bounded for all sufficiently large $R$, the rescaled velocity and pressure, with $P$ normalized to vanish at infinity, are bounded in $L^3(B_s)$ and $L^{\frac{3}{2}}(B_s)$, respectively, for every $s>0$. The construction then extends to all of $\R^3$. This gives our first main result.

\begin{theorem}[Rescaled limits]
\label{thm:limits}
Let $(U,P)$ be a smooth solution of \eqref{eq:NS} satisfying \eqref{eq:basic}. For $R>0$, define
$$
Z_R(y)=R^{\frac{2}{3}}U(Ry),\qquad \Pi_R(y)=R^{\frac{4}{3}}P(Ry).
$$
For a sequence $R_n\to\infty$, write $Z_n=Z_{R_n}$, $\Pi_n=\Pi_{R_n}$, and $\nu_n=\nu_{R_n}$, and denote the mean of $h$ on $A$ by $\displaystyle(h)_A=\frac{1}{|A|}\int_Ah\,\dd y$.
\begin{enumerate}[label=\rm(\roman*),leftmargin=*,itemsep=8pt]
\item \textbf{Limits on a fixed annulus.} If $\displaystyle\sup_n K(R_n)<\infty$, set $p_n=\Pi_n-(\Pi_n)_A$. After extracting a subsequence,
$$
\begin{gathered}
Z_n\rightharpoonup\zeta \quad\text{in }L^3(A),\\
Z_n\otimes Z_n\rightharpoonup S,\qquad p_n\rightharpoonup\pi_A \quad\text{in }L^{\frac{3}{2}}(A).
\end{gathered}
$$
Define $\mathcal R:=S-\zeta\otimes\zeta$. This tensor is symmetric and positive semidefinite almost everywhere, and the limiting fields satisfy
\begin{equation}\label{eq:ER}
\diver(\zeta\otimes\zeta+\mathcal R)+\nabla\pi_A=0, \qquad \diver\zeta=0 \quad\text{in }\mathcal D'(A).
\end{equation}
Set $\displaystyle J_n=\left(p_n+\frac{|Z_n|^2}{2}\right)Z_n$, and consider the measures with densities $J_n$ on $A$, extended by zero to $\partial A$. Along a further subsequence, these measures converge weakly-* on $\overline A$ to a vector-valued Radon measure $J_A$, with $\diver J_A=0$ in $\mathcal D'(A)$ and
\begin{equation}\label{eq:Jannular}
\int_{\overline A}\psi(|y|)\frac{y}{|y|}\cdot\dd J_A(y) =-E\int_1^2\psi(r)\,\dd r \qquad\text{for all }\psi\in C([1,2]).
\end{equation}
The velocity also satisfies $\displaystyle \int_{\partial B_r}\zeta\cdot n\,\dd\sigma=0$ for almost every $r\in(1,2)$.

\item \textbf{Limits on the whole space.} Suppose that $\displaystyle\sup_{R\ge R_0}K(R)<\infty$ for some $R_0>0$, and choose the pressure so that $P(x)\to0$ as $|x|\to\infty$. After extracting a subsequence, there exist $\zeta$, $S$, and $\pi$ such that, for every $s>0$,
$$
\begin{aligned}
Z_n&\rightharpoonup\zeta &&\text{in }L^3(B_s),\\
Z_n\otimes Z_n&\rightharpoonup S &&\text{in }L^{\frac{3}{2}}(B_s),\\
\Pi_n&\rightharpoonup\pi &&\text{in }L^{\frac{3}{2}}(B_s).
\end{aligned}
$$
Define $\mathcal R:=S-\zeta\otimes\zeta$. This tensor is symmetric and positive semidefinite almost everywhere on $\R^3$, and the fields satisfy
\begin{equation}\label{eq:globalER}
\diver(\zeta\otimes\zeta+\mathcal R)+\nabla\pi=0, \qquad \diver\zeta=0 \quad\text{in }\mathcal D'(\R^3).
\end{equation}
Moreover,
\begin{equation}\label{eq:globalsign}
\pi+\frac{|\zeta|^2}{2}+\frac{1}{2}\tr\mathcal R\le0 \quad\text{almost everywhere in }\R^3.
\end{equation}
The vector-valued measures $\left(\Pi_n+\frac{|Z_n|^2}{2}\right)Z_n\,\dd y$ converge weakly-* locally to a vector-valued Radon measure $J$, and
\begin{equation}\label{eq:globalJ}
\nu_n|\nabla Z_n|^2\,\dd y \overset{*}{\rightharpoonup}E\delta_0, \qquad \diver J=-E\delta_0 \quad\text{in }\mathcal D'(\R^3).
\end{equation}
The measure $J$ has no atom at the origin.
\end{enumerate}
\end{theorem}

\begin{remark}[The nonlinear limits]
Equations \eqref{eq:ER} and \eqref{eq:globalER} are stationary Euler--Reynolds systems. The Reynolds stress $\mathcal R=S-\zeta\otimes\zeta$ is the difference between the weak limit of $Z_n\otimes Z_n$ and the tensor product of the limiting velocity with itself \cite[Section~2.2]{DeLellisSzekelyhidi}.
\end{remark}

\begin{remark}
The measures $J_A$ and $J$ retain the value $-E$ through \eqref{eq:Jannular} and \eqref{eq:globalJ}, respectively. Both are nonzero if $E>0$. Weak convergence alone does not identify these measures with the products of the limiting fields.
\end{remark}

Our next result gives annular bounds on $U$ and its vorticity $\omega=\curl U$ that identify these products and imply $U=0$.

\begin{theorem}[Critical annular velocity and vorticity bounds]
\label{thm:velocityvorticity}
Let $(U,P)$ be a smooth solution of \eqref{eq:NS} with $U(x)\to0$ as $|x|\to\infty$, and write $\omega=\curl U$. Fix $1<q\le\frac{9}{5}$ and set $m=\frac{2q}{q-1}\ge\frac{9}{2}$. If, for some $R_0>0$,
\begin{equation}\label{eq:crit}
\sup_{R\ge R_0}\left( R^{\frac{2}{3}-\frac{3}{m}}\|U\|_{L^m(A_R)} +R^{\frac{5}{3}-\frac{3}{q}}\|\omega\|_{L^q(A_R)} \right)<\infty,
\end{equation}
then $U=0$.
\end{theorem}

The velocity bound in \eqref{eq:crit} controls $K(R)$ uniformly for all sufficiently large $R$. Together, the velocity and vorticity bounds give strong $L^3$ convergence of $Z_n$ to $\zeta$ on fixed annuli along a subsequence. Thus $S=\zeta\otimes\zeta$, $\mathcal R=0$, and the limit solves the stationary Euler equations.

By Lemma~\ref{lem:criticalpressure}, the rescaled pressures $\Pi_n$ are bounded in $L^{\frac{m}{2}}(A)$ and converge weakly to $\pi$ along a further subsequence. Since $(\frac{m}{2})'=q$ and $Z_n\to\zeta$ strongly in $L^q(A)$, we can pass to the limit in the integral of $\Pi_nZ_n\cdot\frac{y}{|y|}$. Strong $L^3(A)$ convergence gives convergence of the cubic term. Hence \eqref{eq:introflux} gives
$$
\int_A\left(\pi+\frac{|\zeta|^2}{2}\right)\zeta\cdot\frac{y}{|y|}\,\dd y=-E.
$$
To conclude that $U=0$, it remains to prove that this integral vanishes.
\begin{lemma}[Cancellation for stationary Euler fields]
\label{lem:Euler-cancellation}
Let $1<q\le3$, let $q'$ denote the conjugate exponent, and set $m=2q'=\frac{2q}{q-1}$. Suppose that $(u,p)$ satisfies
$$
\diver(u\otimes u)+\nabla p=0,\qquad \diver u=0 \quad\text{in }\mathcal D'(\R^3\setminus\{0\}),
$$
with
$$
u\in W^{1,q}_{\loc}(\R^3\setminus\{0\};\R^3) \cap L^m_{\loc}(\R^3\setminus\{0\};\R^3), \qquad p\in L^{\frac{m}{2}}_{\loc}(\R^3\setminus\{0\}).
$$
Assume
\begin{equation}\label{eq:Eulercrit}
\sup_{0<r<1}r^{\frac{2}{3}-\frac{3}{m}}\|u\|_{L^m(A_r)}<\infty
\end{equation}
Then, with $B=p+\frac{|u|^2}{2}$,
\begin{equation}\label{eq:Eulercancel}
\int_{\partial B_r}Bu\cdot n\,\dd\sigma=0 \quad\text{for almost every }r>0.
\end{equation}
Neither homogeneity nor a sign condition on $B$ is required.
\end{lemma}
\begin{remark}
For smooth stationary Euler fields with velocity homogeneous of degree $-\frac{2}{3}$, Shvydkoy proved that the integral in \eqref{eq:Eulercancel} vanishes \cite[Lemma~6.1]{Shvydkoy}.
\end{remark}
To conclude the proof of Theorem~\ref{thm:velocityvorticity}, we apply the lemma above with $u=\zeta$ and $p=\pi$. The velocity and vorticity estimates give the local $W^{1,q}$ regularity of $\zeta$ away from the origin. The bounds for $Z_n$ and $\Pi_n$ pass to their weak limits on each $A_r$, uniformly in $r$. They give \eqref{eq:Eulercrit} for $\zeta$ and the required local integrability of $\pi$.  The cancellation identity then gives $E=0$, and hence $U=0$.

We now discuss how this result relates to previous results in the literature.
\begin{remark}[The case $q=\frac{3}{2}$]
For $q=\frac{3}{2}$ and $m=6$, condition \eqref{eq:crit} becomes
\begin{equation}\label{eq:simple}
\sup_{R\ge R_0}\left( R^{\frac{1}{6}}\|U\|_{L^6(A_R)} +R^{-\frac{1}{3}}\|\omega\|_{L^{\frac{3}{2}}(A_R)} \right)<\infty.
\end{equation}
Taking $q=\ell=6$ in the estimate of Seregin and Wang \cite[Theorem~1.1(i)]{SereginWang} gives
$$
E\le C\liminf_{R\to\infty} \left(R^{\frac{1}{6}}\|U\|_{L^6(A_R)}\right)^3.
$$
A zero limit inferior gives $U=0$. The cited theorem also gives triviality under a smallness condition relative to $E$. Theorem~\ref{thm:velocityvorticity} gives triviality from boundedness of both quantities in \eqref{eq:simple}, with no smallness requirement. One may impose the corresponding bound on $\nabla U$, since $|\omega|\le C|\nabla U|$.
\end{remark}

\begin{remark}[The case $q=\frac{9}{5}$]
For $q=\frac{9}{5}$ and $m=\frac{9}{2}$, condition \eqref{eq:crit} becomes
$$
\sup_{R\ge R_0}\left(\|U\|_{L^{\frac{9}{2}}(A_R)}+\|\omega\|_{L^{\frac{9}{5}}(A_R)}\right)<\infty.
$$
Note that these bounds require only uniform control on sufficiently large annuli, rather than the global integrability conditions $U\in L^{\frac{9}{2}}(\R^3)$ and $\omega\in L^{\frac{9}{5}}(\R^3)$ considered by Galdi \cite{Galdi} and Chae and Wolf \cite[Remark~1.2]{ChaeWolf}, respectively. Moreover, at this exponent, the velocity bound follows from the vorticity bound alone, which leads to the following corollary.

\end{remark}

\begin{corollary}[Critical annular vorticity bound]\label{cor:annular-vorticity}
Let $(U,P)$ be a smooth solution of \eqref{eq:NS} with $U(x)\to0$ as $|x|\to\infty$. If, for some $R_0>0$,
\begin{equation}\label{eq:annular-vorticity-endpoint}
\sup_{R\ge R_0}\|\curl U\|_{L^{\frac{9}{5}}(A_R)}<\infty,
\end{equation}
then $U=0$.
\end{corollary}
Our next result uses estimates only along a sequence of annuli $A_{R_n}$. They give a stationary Euler limit on $A$, homogeneous of degree $-\frac{2}{3}$. This allows the limiting velocity to be extended to $\R^3\setminus\{0\}$ together with a compatible pressure.

To state the criterion, introduce the Cartesian differential operators
$$
\Omega_{ij}=x_i\partial_j-x_j\partial_i \quad(1\le i<j\le3),\qquad \Dilation U=(x\cdot\nabla)U+\frac{2}{3}U.
$$
The operators $\Omega_{ij}$ act on each component of $U$ by
$$
(\Omega_{ij}U)_k=x_i\partial_jU_k-x_j\partial_iU_k, \qquad k=1,2,3.
$$
The choice of $\Dilation$ follows from the identity
$$
\frac{\dd}{\dd\lambda} \left(\lambda^{\frac{2}{3}}U(\lambda x)\right) =\lambda^{-\frac{1}{3}}(\Dilation U)(\lambda x).
$$
We can now state our third main theorem.
\begin{theorem}[Derivative estimates along a sequence of annuli]
\label{thm:angularcriteria}
Let $(U,P)$ be a smooth solution of \eqref{eq:NS} with $U(x)\to0$ as $|x|\to\infty$. Fix $1<q\le\frac{9}{5}$ and set $m=\frac{2q}{q-1}$. Suppose that, for some sequence $R_n\to\infty$,
\begin{equation}\label{eq:angularbound}
\begin{gathered}
\sup_n R_n^{\frac{2}{3}-\frac{3}{m}}\|U\|_{L^m(A_{R_n})}<\infty,\\
\sup_n R_n^{\frac{2}{3}-\frac{3}{q}} \sum_{i<j}\|\Omega_{ij}U\|_{L^q(A_{R_n})}<\infty,
\end{gathered}
\end{equation}
and
\begin{equation}\label{eq:dilation}
R_n^{\frac{2}{3}-\frac{3}{q}}\|\Dilation U\|_{L^q(A_{R_n})} \longrightarrow0.
\end{equation}
Then $U=0$.
\end{theorem}
The following remarks explain how the assumptions of Theorem~\ref{thm:angularcriteria} lead to a homogeneous stationary Euler limit and how the cancellation argument applies to this limit.
\begin{remark}[Compactness and homogeneity]
The bounds in \eqref{eq:angularbound} and \eqref{eq:dilation} imply that the rescaled velocities $Z_n=Z_{R_n}$ are uniformly bounded in $W^{1,q}(A;\R^3)\cap L^m(A;\R^3)$. By compactness and interpolation, after extracting a subsequence,
\begin{equation}\label{eq:angularlimit}
\begin{gathered}
Z_n\longrightarrow\zeta \quad\text{strongly in }L^3(A),\\
\zeta\in W^{1,q}(A;\R^3)\cap L^m(A;\R^3).
\end{gathered}
\end{equation}
Moreover, the dilation condition \eqref{eq:dilation} gives
$$
(y\cdot\nabla)\zeta+\frac{2}{3}\zeta=0 \quad\text{in }\mathcal D'(A),
$$
so that $\zeta$ is homogeneous of degree $-\frac{2}{3}$ on $A$.
\end{remark}

\begin{remark}[Extension and cancellation]
The homogeneity of $\zeta$ allows us to extend the limiting velocity and, up to an additive constant, the pressure to $\R^3\setminus\{0\}$ as a stationary Euler solution $(\widetilde\zeta,\widehat\pi)$, with homogeneity degrees $-\frac{2}{3}$ and $-\frac{4}{3}$, respectively. The strong convergence in \eqref{eq:angularlimit}, together with the pressure estimates and \eqref{eq:introflux}, yields
$$
\int_A\left(\pi_A+\frac{|\zeta|^2}{2}\right)\zeta\cdot\frac{y}{|y|}\,\dd y=-E.
$$
Since the velocity flux vanishes by Theorem~\ref{thm:limits}\textup{(i)}, subtracting a constant from $\pi_A$ does not change this integral. The homogeneous extension satisfies the hypotheses of Lemma~\ref{lem:Euler-cancellation}, and hence the integral vanishes, giving $E=0$ and $U=0$.
\end{remark}
\begin{remark}[Relation to the preceding criterion]
Both theorems use the same cancellation argument. In Theorem~\ref{thm:velocityvorticity}, estimates at every sufficiently large radius give convergence on every fixed annulus. In Theorem~\ref{thm:angularcriteria}, convergence holds on $A$, and homogeneity gives the extension to all radii.
\end{remark}

The paper is organized as follows. Section~\ref{sec:limits} is devoted to the proof of Theorem~\ref{thm:limits}, while Section~\ref{sec:Euler-cancellation} establishes the Euler cancellation lemma. Theorem~\ref{thm:velocityvorticity} and Corollary~\ref{cor:annular-vorticity} are proved in Sections~\ref{sec:velocityvorticity} and \ref{sec:annular-vorticity}, respectively. Section~\ref{sec:angular} is devoted to the proof of Theorem~\ref{thm:angularcriteria}. Finally, the appendix collects the energy identities and auxiliary annular estimates.

\noindent\textbf{Relation to the work of Wu.}
During the preparation of this manuscript, the author became aware of Wu's preprint. The arguments were developed independently. In the first version \cite{WuBlowDown}, Wu uses the same rescaling $R^{\frac{2}{3}}U(R\,\cdot)$, obtains a stationary Euler limit, proves that its energy flux vanishes, and uses a harmonic cutoff to deduce $E=0$. Here \eqref{eq:introflux} identifies the integral on $A$ with $-E$. Wu uses renormalized Bernoulli identities at infinity. Lemma~\ref{lem:Euler-cancellation} gives cancellation through a condition near the origin.

\section{Proof of Theorem~\ref{thm:limits}}
\label{sec:limits}
For a sequence $R_n\to\infty$, set
$$
Z_n(y)=R_n^{\frac{2}{3}}U(R_ny), \qquad \Pi_n(y)=R_n^{\frac{4}{3}}P(R_ny), \qquad \nu_n=R_n^{-\frac{1}{3}}.
$$
We use $A=\{1<|y|<2\}$ and the identity $K(R_n)=\|Z_n\|_{L^3(A)}^3$.

\subsection{Limits on the annulus}

\begin{proof}[Proof of \textup{(i)}]
Set $p_n=\Pi_n-(\Pi_n)_A$. The bound on $K(R_n)$ bounds $Z_n$ in $L^3(A)$ and $Z_n\otimes Z_n$ in $L^{\frac{3}{2}}(A)$. By weak compactness, after extracting a subsequence,
$$
\begin{aligned}
Z_n&\rightharpoonup\zeta \quad\text{in }L^3(A),\\
Z_n\otimes Z_n&\rightharpoonup S \quad\text{in }L^{\frac{3}{2}}(A).
\end{aligned}
$$
By Lemma~\ref{lem:pressure}, the normalized pressure satisfies
$$
\|p_n\|_{L^{\frac{3}{2}}(A)} \le C\left(K(R_n)^{\frac{2}{3}}+R_n^{-\frac{1}{6}}E^{\frac{1}{2}}\right).
$$
The right-hand side is uniformly bounded, so a further subsequence satisfies
$$
p_n\rightharpoonup\pi_A \quad\text{in }L^{\frac{3}{2}}(A).
$$
Testing the weak convergence of $p_n$ against $1\in L^3(A)$ gives $\displaystyle\int_A\pi_A\,\dd y=\lim_{n\to\infty}\int_Ap_n\,\dd y=0$.

We define the tensor
$$
\mathcal R:=S-\zeta\otimes\zeta \in L^{\frac{3}{2}}(A;\R^{3\times3}).
$$
The rescaled velocity $Z_n$ and normalized pressure $p_n$ satisfy
$$
-\nu_n\Delta Z_n+\diver(Z_n\otimes Z_n)+\nabla p_n=0, \qquad \diver Z_n=0,
$$
where $\nu_n=R_n^{-\frac{1}{3}}\to0$.

For every $\phi\in C_c^\infty(A;\R^3)$, integration by parts gives
\begin{equation}\label{eq:annular-weak-form}
\int_A(Z_n\otimes Z_n):\nabla\phi\,\dd y +\int_Ap_n\diver\phi\,\dd y =\nu_n\int_A\nabla Z_n:\nabla\phi\,\dd y.
\end{equation}
By the change of variables $x=R_ny$ and the Cauchy--Schwarz inequality, we obtain
$$
\left|\nu_n\int_A\nabla Z_n:\nabla\phi\,\dd y\right| \le R_n^{-\frac{1}{6}}E^{\frac{1}{2}}\|\nabla\phi\|_{L^2(A)} \longrightarrow0.
$$
Passing to the weak limits in \eqref{eq:annular-weak-form}, we obtain $\displaystyle\int_A(S:\nabla\phi+\pi_A\diver\phi)\,\dd y=0$. Similarly, for every $\vartheta\in C_c^\infty(A)$,
\begin{equation}\label{eq:annular-divergence-free}
\int_A\zeta\cdot\nabla\vartheta\,\dd y =\lim_{n\to\infty}\int_AZ_n\cdot\nabla\vartheta\,\dd y=0.
\end{equation}
Together these identities give
$$
\diver S+\nabla\pi_A=0, \qquad \diver\zeta=0 \quad\text{in }\mathcal D'(A).
$$
Substituting $\mathcal R=S-\zeta\otimes\zeta$ gives
$$
\diver(\zeta\otimes\zeta+\mathcal R)+\nabla\pi_A=0, \qquad \diver\zeta=0 \quad\text{in }\mathcal D'(A).
$$
Since each $Z_n\otimes Z_n$ is symmetric, so are $S$ and $\mathcal R$. For $\xi\in\R^3$ and nonnegative $\varphi\in C_c^\infty(A)$,
$$
\begin{aligned}
0 \le \int_A\varphi|\xi\cdot(Z_n-\zeta)|^2\,\dd y &=\int_A\varphi\,\xi\cdot(Z_n\otimes Z_n)\xi\,\dd y\\
&\quad-2\int_A\varphi(\xi\cdot Z_n)(\xi\cdot\zeta)\,\dd y+\int_A\varphi|\xi\cdot\zeta|^2\,\dd y.
\end{aligned}
$$
The first term converges by the weak convergence of $Z_n\otimes Z_n$. For the second, weak convergence of $Z_n$ gives
$$
\int_A\varphi(\xi\cdot Z_n)(\xi\cdot\zeta)\,\dd y \longrightarrow \int_A\varphi|\xi\cdot\zeta|^2\,\dd y,
$$
since $\varphi(\xi\cdot\zeta)\in L^{\frac{3}{2}}(A)$. By the definition of $\mathcal R$,
$$
\begin{aligned}
\int_A \varphi\,\xi\cdot\mathcal R\xi\,\dd y &=\int_A \varphi\,\xi\cdot S\xi\,\dd y -\int_A \varphi\,\xi\cdot(\zeta\otimes\zeta)\xi\,\dd y\\
&=\int_A\varphi\,\xi\cdot S\xi\,\dd y-\int_A\varphi|\xi\cdot\zeta|^2\,\dd y\\
&=\lim_{n\to\infty} \int_A \varphi\,|\xi\cdot(Z_n-\zeta)|^2\,\dd y \ge 0.
\end{aligned}
$$
Thus for each $\xi\in\R^3$,
$$
\xi\cdot\mathcal R(y)\xi\ge0 \quad \text{for almost every} \quad y\in A.
$$
Let $N_\xi$ be the null set where this inequality fails. Since $\mathbb Q^3$ is countable,
$$
N=\bigcup_{\eta\in\mathbb Q^3}N_\eta
$$
has measure zero. For $y\in A\setminus N$, the inequality holds for every $\eta\in\mathbb Q^3$. Since $\xi\mapsto\xi\cdot\mathcal R(y)\xi$ is continuous, it holds for every $\xi\in\R^3$.

To construct $J_A$, set
$$
J_n=\left(p_n+\frac{|Z_n|^2}{2}\right)Z_n.
$$
By H\"older's inequality and the uniform bounds on $p_n$ and $Z_n$,
$$
\|J_n\|_{L^1(A)} \le \|p_n\|_{L^{\frac{3}{2}}(A)}\|Z_n\|_{L^3(A)} +\frac{1}{2}\|Z_n\|_{L^3(A)}^3 \le C,
$$
where $C$ is independent of $n$. For each $n$, define a vector-valued measure $\mu_n$ on $\overline A$ by
$$
\mu_n(B)=\int_{B\cap A}J_n(y)\,\dd y \qquad\text{for every Borel set }B\subset\overline A.
$$
The preceding estimate gives, for every $\eta\in C(\overline A;\R^3)$,
$$
\bigl|\langle\mu_n,\eta\rangle\bigr| =\left|\int_A \eta\cdot J_n\,\dd y\right| \le \|\eta\|_\infty\|J_n\|_{L^1(A)} \le C\|\eta\|_\infty.
$$
Thus $(\mu_n)$ is bounded in $C(\overline A;\R^3)^*$. Since $C(\overline A;\R^3)$ is separable, it follows from \cite[Corollary~3.30]{Brezis} and the Riesz--Markov representation theorem that there is a finite vector-valued Radon measure $J_A$ on $\overline A$ such that, along a further subsequence,
\begin{equation}\label{eq:JA-weakstar-tests}
\int_A \eta\cdot J_n\,\dd y \longrightarrow \int_{\overline A}\eta\cdot\dd J_A \qquad\text{for every }\eta\in C(\overline A;\R^3).
\end{equation}
We next prove that
\begin{equation}\label{eq:annular-flux-proof}
\int_{\overline A}\psi(|y|)\frac{y}{|y|}\cdot\dd J_A(y) =-E\int_1^2\psi(r)\,\dd r \qquad\text{for all }\psi\in C([1,2]).
\end{equation}
Fix $\psi\in C([1,2])$ and take $\eta(y)=\psi(|y|)\frac{y}{|y|}$ in \eqref{eq:JA-weakstar-tests}. The function $f(y)=|y|$ satisfies
$$
\nabla f(y)=\frac{y}{|y|}, \qquad |\nabla f(y)|=1 \quad\text{for every }y\in A,
$$
and $A\cap f^{-1}(r)=\partial B_r$ for $r\in(1,2)$. By Proposition~\ref{prop:coarea},
\begin{equation}\label{eq:annular-coarea}
\int_A g(y)\,\dd y =\int_1^2 \left(\int_{\partial B_r}g(y)\,\dd\sigma(y)\right)\dd r \qquad\text{for every }g\in L^1(A).
\end{equation}
Taking $g(y)=\eta(y)\cdot J_n(y)\in L^1(A)$ gives
\begin{equation}\label{eq:annular-coarea-tests}
\begin{aligned}
\int_A \eta\cdot J_n\,\dd y &=\int_A \psi(|y|)\frac{y}{|y|}\cdot J_n(y)\,\dd y\\
&=\int_1^2 \left(\int_{\partial B_r} \psi(|y|)\frac{y}{|y|}\cdot J_n(y)\,\dd\sigma(y)\right)\dd r.
\end{aligned}
\end{equation}
On $\partial B_r$, $|y|=r$ and $y/r=n$. Hence \eqref{eq:annular-coarea-tests} and the definition of $J_n$ give
$$
\begin{aligned}
\int_A \psi(|y|)\frac{y}{|y|}\cdot J_n(y)\,\dd y &=\int_1^2\psi(r) \left[\int_{\partial B_r}J_n\cdot n\,\dd\sigma\right]\dd r\\
&=\int_1^2\psi(r) \left[\int_{\partial B_r} \left(p_n+\frac{|Z_n|^2}{2}\right)Z_n\cdot n\,\dd\sigma\right]\dd r.
\end{aligned}
$$
Writing $p_n=\Pi_n-(\Pi_n)_A$ in the inner integral and using
$$
\int_{\partial B_r}Z_n\cdot n\,\dd\sigma =\int_{B_r}\diver Z_n\,\dd y=0 \qquad (1<r<2),
$$
we obtain
$$
\begin{aligned}
\int_{\partial B_r}J_n\cdot n\,\dd\sigma &=\int_{\partial B_r} \left(\Pi_n+\frac{|Z_n|^2}{2}\right)Z_n\cdot n\,\dd\sigma -(\Pi_n)_A\int_{\partial B_r}Z_n\cdot n\,\dd\sigma\\
&=\Phi_{R_n}(r)=\Phi(R_n r),
\end{aligned}
$$
where the last equality uses \eqref{eq:rescaled-flux}.

It follows that
\begin{equation}\label{eq:annular-flux-tests}
\int_A \psi(|y|)\frac{y}{|y|}\cdot J_n(y)\,\dd y=\int_1^2\psi(r)\Phi(R_n r)\,\dd r.
\end{equation}
The change of variables $\rho=R_n r$ and \eqref{eq:introflux} give
$$
\left|\int_1^2\psi(r)\bigl(\Phi(R_n r)+E\bigr)\,\dd r\right| \le \frac{\|\psi\|_\infty}{R_n} \int_{R_n}^{2R_n}|\Phi(\rho)+E|\,\dd\rho \longrightarrow0.
$$
Combining \eqref{eq:JA-weakstar-tests}, \eqref{eq:annular-flux-tests}, and the limit above gives
$$
\begin{aligned}
\int_{\overline A}\psi(|y|)\frac{y}{|y|}\cdot\dd J_A(y) &=\lim_{n\to\infty}\int_A \psi(|y|)\frac{y}{|y|}\cdot J_n(y)\,\dd y\\
&=\lim_{n\to\infty}\int_1^2\psi(r)\Phi(R_n r)\,\dd r\\
&=-E\int_1^2\psi(r)\,\dd r.
\end{aligned}
$$
The rescaled fields $(Z_n,\Pi_n)$ satisfy the local energy equality
$$
\diver\!\left[\left(\Pi_n+\frac{|Z_n|^2}{2}\right)Z_n\right] =\nu_n\Delta\!\left(\frac{|Z_n|^2}{2}\right) -\nu_n|\nabla Z_n|^2.
$$
Since $\diver((\Pi_n)_AZ_n)=0$, the left-hand side is $\diver J_n$. For $\varphi\in C_c^\infty(A)$, integration by parts gives
$$
\int_AJ_n\cdot\nabla\varphi\,\dd y =-\frac{\nu_n}{2}\int_A|Z_n|^2\Delta\varphi\,\dd y +\nu_n\int_A\varphi|\nabla Z_n|^2\,\dd y.
$$
H\"older's inequality and a change of variables give
$$
\begin{aligned}
\left|\int_A J_n\cdot\nabla\varphi\,\dd y\right| &\le C_A\nu_n\|\Delta\varphi\|_\infty\|Z_n\|_{L^3(A)}^2+\|\varphi\|_\infty\int_{A_{R_n}}|\nabla U|^2\,\dd x.
\end{aligned}
$$
The first term tends to zero by the uniform $L^3(A)$ bound and $\nu_n\to0$. The second also vanishes, since $A_{R_n}\subset\{|x|>R_n\}$ and $|\nabla U|^2\in L^1(\R^3)$. Thus
$$
\int_A\nabla\varphi\cdot\dd J_A =\lim_{n\to\infty}\int_A J_n\cdot\nabla\varphi\,\dd y=0,
$$
and hence
$$
\diver J_A=0 \quad\text{in }\mathcal D'(A).
$$
Finally, we prove that
$$
\int_{\partial B_r}\zeta\cdot n\,\dd\sigma=0 \qquad\text{for almost every }r\in(1,2).
$$
For $\psi\in C_c^\infty(1,2)$, test \eqref{eq:annular-divergence-free} with $y\mapsto\psi(|y|)$ and apply \eqref{eq:annular-coarea} to obtain
$$
\begin{aligned}
0 &=\int_A \psi'(|y|)\zeta(y)\cdot\frac{y}{|y|}\,\dd y=\int_1^2\psi'(r) \left(\int_{\partial B_r}\zeta\cdot n\,\dd\sigma\right)\dd r.
\end{aligned}
$$
Set $\displaystyle F(r)=\int_{\partial B_r}\zeta\cdot n\,\dd\sigma$ for almost every $r\in(1,2)$. By coarea,
$$
\int_1^2 |F(r)|\,\dd r \le \int_1^2 \left(\int_{\partial B_r}|\zeta|\,\dd\sigma\right)\dd r =\int_A|\zeta(y)|\,\dd y<\infty,
$$
since $\zeta\in L^3(A)$ and $A$ has finite measure. The preceding identity becomes
$$
0=\int_1^2\psi'(r)F(r)\,\dd r.
$$
Hence there is a constant $c$ such that $F(r)=c$ for almost every $r\in(1,2)$.

Each $Z_n$ is smooth and divergence free throughout $B_r$. Thus coarea and the divergence theorem give
$$
\begin{aligned}
\int_A Z_n(y)\cdot\frac{y}{|y|}\,\dd y &=\int_1^2\left(\int_{\partial B_r}Z_n\cdot n\,\dd\sigma\right)\dd r\\
&=\int_1^2\left(\int_{B_r}\diver Z_n\,\dd y\right)\dd r =0.
\end{aligned}
$$
Testing $Z_n\rightharpoonup\zeta$ against $y\mapsto\frac{y}{|y|}\in L^{\frac{3}{2}}(A;\R^3)$ gives
$$
\int_A\zeta(y)\cdot\frac{y}{|y|}\,\dd y =\lim_{n\to\infty}\int_A Z_n(y)\cdot\frac{y}{|y|}\,\dd y =0.
$$
By the definition of $F$ and coarea,
$$
\begin{aligned}
c=\int_1^2 F(r)\,\dd r &=\int_1^2\left(\int_{\partial B_r} \zeta(y)\cdot n\,\dd\sigma(y)\right)\dd r\\
&=\int_A\zeta(y)\cdot\frac{y}{|y|}\,\dd y=0
\end{aligned}
$$
Consequently,
$$
\int_{\partial B_r}\zeta\cdot n\,\dd\sigma=0 \qquad\text{for almost every }r\in(1,2).
$$
\end{proof}

\subsection{Limits on the whole space}

\begin{proof}[Proof of \textup{(ii)}]
Assume $\displaystyle\sup_{R\ge R_0}K(R)<\infty$. For $0<R\le R_0$,
$$
K(R)\le CR^2\|U\|_{L^\infty(B_{2R_0})}^3.
$$
Since $U$ is bounded on $B_{2R_0}$, the assumption at large radii gives
$$
M:=\sup_{R>0}K(R)<\infty.
$$

Fix $s>0$ and set $t_j=s2^{-j-1}$ for $j\ge0$. The annuli $A_{t_j}$ are disjoint and cover $B_s$ up to a null set, so
\begin{equation}\label{eq:ball-annular-decomposition}
\begin{aligned}
\int_{B_s}|Z_n|^3\,\dd y &=\sum_{j=0}^{\infty}\int_{A_{t_j}}|Z_n|^3\,\dd y,\\
\int_{B_s}|\Pi_n|^{\frac{3}{2}}\,\dd y &=\sum_{j=0}^{\infty}\int_{A_{t_j}}|\Pi_n|^{\frac{3}{2}}\,\dd y.
\end{aligned}
\end{equation}
For every $t>0$, the change of variables $x=R_ny$ gives
\begin{equation}\label{eq:ball-velocity-estimate}
\int_{A_t}|Z_n(y)|^3\,\dd y =\frac{1}{R_n}\int_{A_{R_nt}}|U(x)|^3\,\dd x =tK(R_nt)\le Mt.
\end{equation}
With $P$ normalized to vanish at infinity, \eqref{eq:canonicalP} gives
$$
\Pi_n=\sum_{i,j=1}^3\Riesz_i\Riesz_j(Z_{n,i}Z_{n,j}).
$$
Since $U\in L^6(\R^3)$ by Proposition~\ref{prop:bound-K}, each $Z_n$ belongs to $L^6(\R^3)$. Lemma~\ref{lem:criticalpressure} gives, for every $t>0$,
\begin{equation}\label{eq:ball-pressure-estimate}
\int_{A_t}|\Pi_n|^{\frac{3}{2}}\,\dd y\le CMt.
\end{equation}
Substituting \eqref{eq:ball-velocity-estimate} and \eqref{eq:ball-pressure-estimate} into \eqref{eq:ball-annular-decomposition} and using
$\displaystyle\sum_{j=0}^{\infty}t_j=s\sum_{j=0}^{\infty}2^{-j-1}=s,$ we obtain
$$
\begin{aligned}
\int_{B_s}|Z_n|^3\,\dd y &\le M\sum_{j=0}^{\infty}t_j=Ms,\\
\int_{B_s}|\Pi_n|^{\frac{3}{2}}\,\dd y &\le CM\sum_{j=0}^{\infty}t_j=CMs.
\end{aligned}
$$
For the quadratic tensors,
$$
\|Z_n\otimes Z_n\|_{L^{\frac{3}{2}}(B_s)} =\|Z_n\|_{L^3(B_s)}^2 \le M^{\frac{2}{3}}s^{\frac{2}{3}}.
$$

By weak compactness and a diagonal extraction over the balls $B_j$, $j\ge1$, we obtain a single subsequence. Its weak limits agree on overlapping balls.

Along this subsequence,
$$
\begin{aligned}
Z_n&\rightharpoonup\zeta &&\text{in }L^3_{\loc}(\R^3),\\
Z_n\otimes Z_n&\rightharpoonup S &&\text{in }L^{\frac{3}{2}}_{\loc}(\R^3),\\
\Pi_n&\rightharpoonup\pi &&\text{in }L^{\frac{3}{2}}_{\loc}(\R^3).
\end{aligned}
$$
The rescaled fields satisfy
$$
-\nu_n\Delta Z_n+(Z_n\cdot\nabla)Z_n+\nabla\Pi_n=0, \qquad \diver Z_n=0 \quad\text{in }\R^3.
$$
Since $\diver Z_n=0$, testing against $\phi\in C_c^\infty(\R^3;\R^3)$ and integrating by parts gives
$$
\int_{\R^3}(Z_n\otimes Z_n):\nabla\phi\,\dd y +\int_{\R^3}\Pi_n\diver\phi\,\dd y =\nu_n\int_{\R^3}\nabla Z_n:\nabla\phi\,\dd y.
$$

Since $\|\nabla Z_n\|_{L^2(\R^3)}=R_n^{\frac{1}{6}}E^{\frac{1}{2}}$ and $\nu_n=R_n^{-\frac{1}{3}}$, the Cauchy--Schwarz inequality gives
$$
\begin{aligned}
\left|\nu_n\int_{\R^3}\nabla Z_n:\nabla\phi\,\dd y\right| &\le\nu_n\|\nabla Z_n\|_{L^2(\R^3)}\|\nabla\phi\|_{L^2(\R^3)}\\
&=R_n^{-\frac{1}{6}}E^{\frac{1}{2}}\|\nabla\phi\|_{L^2(\R^3)} \longrightarrow0.
\end{aligned}
$$
Choose $s>0$ such that $\supp\phi\subset B_s$. Passing to the weak limits of $Z_n\otimes Z_n$ and $\Pi_n$ in $L^{\frac{3}{2}}(B_s)$ gives
$$
\int_{\R^3}S:\nabla\phi\,\dd y +\int_{\R^3}\pi\diver\phi\,\dd y=0.
$$
Since $\phi$ was arbitrary,
$$
\diver S+\nabla\pi=0 \quad\text{in }\mathcal D'(\R^3).
$$

For every $\psi\in C_c^\infty(\R^3)$, weak convergence on a ball containing $\supp\psi$ gives
$$
\int_{\R^3}\zeta\cdot\nabla\psi\,\dd y =\lim_{n\to\infty}\int_{\R^3}Z_n\cdot\nabla\psi\,\dd y=0.
$$
Thus $\diver\zeta=0$ in $\mathcal D'(\R^3)$.

Set $\mathcal R=S-\zeta\otimes\zeta$. As in part~(i), $\mathcal R$ is symmetric and positive semidefinite almost everywhere on each $B_j$. Substituting $S=\zeta\otimes\zeta+\mathcal R$ gives
$$
\diver(\zeta\otimes\zeta+\mathcal R)+\nabla\pi=0, \qquad \diver\zeta=0 \quad\text{in }\mathcal D'(\R^3).
$$

With $P$ normalized to vanish at infinity, \eqref{eq:Qsign} in Proposition~\ref{prop:canonical-pressure} gives
$$
Q=P+\frac{|U|^2}{2}\le0.
$$
Consequently, the rescaled head pressures satisfy
$$
\Pi_n+\frac{|Z_n|^2}{2}=R_n^{\frac{4}{3}}Q(R_n\,\cdot)\le0.
$$
Fix $s>0$. Since $|Z_n|^2=\tr(Z_n\otimes Z_n)$, weak convergence gives
$$
\Pi_n+\frac{|Z_n|^2}{2}\rightharpoonup\pi+\frac{1}{2}\tr S\qquad\text{in }L^{\frac{3}{2}}(B_s).
$$
Thus, for every nonnegative $\varphi\in L^3(B_s)$,
$$
\int_{B_s}\left(\pi+\frac{1}{2}\tr S\right)\varphi\,\dd y
=\lim_{n\to\infty}\int_{B_s}\left(\Pi_n+\frac{|Z_n|^2}{2}\right)\varphi\,\dd y\le0.
$$
Since $s>0$ was arbitrary,
$$
\pi+\frac{1}{2}\tr S\le0\qquad\text{almost everywhere in }\R^3.
$$
By definition, $\tr S=|\zeta|^2+\tr\mathcal R$. Thus
$$
\pi+\frac{|\zeta|^2}{2}+\frac{1}{2}\tr\mathcal R\le0\qquad\text{almost everywhere in }\R^3,
$$
which proves \eqref{eq:globalsign}.
For the vector fields
$$
\mathcal J_n=\left(\Pi_n+\frac{|Z_n|^2}{2}\right)Z_n
$$
the bounds on $B_s$ and H\"older's inequality give
$$
\begin{aligned}
\int_{B_s}|\mathcal J_n|\,\dd y &\le\|\Pi_n\|_{L^{\frac{3}{2}}(B_s)}\|Z_n\|_{L^3(B_s)} +\frac{1}{2}\|Z_n\|_{L^3(B_s)}^3\\
&\le CMs.
\end{aligned}
$$
The measures $\mathcal J_n\,\dd y$ have uniformly bounded total variation on each ball. Weak-* compactness and a diagonal extraction yield a locally finite vector-valued Radon measure $J$ such that
$$
\mathcal J_n\,\dd y\overset{*}{\rightharpoonup}J \quad\text{locally on }\R^3.
$$
Let $f$ be a continuous vector field with compact support in $B_s$ and $\|f\|_\infty\le1$. By weak-* convergence,
$$
\left|\int_{B_s}f\cdot\dd J\right| =\lim_{n\to\infty}\left|\int_{B_s}f\cdot\mathcal J_n\,\dd y\right| \le CMs.
$$
Taking the supremum over these test fields gives
$$
|J|(B_s)\le CMs \qquad(s>0).
$$
Letting $s\to0$ gives $|J|(\{0\})=0$.

For $\varphi\in C_0(\R^3)$, the rescaling and the change of variables $x=R_n y$ give
$$
\int_{\R^3}\varphi\nu_n|\nabla Z_n|^2\,\dd y =\int_{\R^3}\varphi\!\left(\frac{x}{R_n}\right)|\nabla U(x)|^2\,\dd x.
$$
The integrand converges pointwise to $\varphi(0)|\nabla U(x)|^2$ and is bounded in absolute value by $\|\varphi\|_\infty|\nabla U(x)|^2$. Dominated convergence gives
$$
\int_{\R^3}\varphi\nu_n|\nabla Z_n|^2\,\dd y\longrightarrow E\varphi(0).
$$
This proves the first convergence in \eqref{eq:globalJ},
$$
\nu_n|\nabla Z_n|^2\,\dd y\overset{*}{\rightharpoonup}E\delta_0.
$$
Taking the scalar product of the rescaled equation with $Z_n$, as in part~(i), gives
$$
\diver\mathcal J_n =\nu_n\Delta\!\left(\frac{|Z_n|^2}{2}\right)-\nu_n|\nabla Z_n|^2.
$$
For $\varphi\in C_c^\infty(\R^3)$, integration by parts yields
$$
-\int_{\R^3}\mathcal J_n\cdot\nabla\varphi\,\dd y =\frac{\nu_n}{2}\int_{\R^3}|Z_n|^2\Delta\varphi\,\dd y -\int_{\R^3}\varphi\,    \nu_n|\nabla Z_n|^2\,\dd y.
$$
Choose $s>0$ such that $\supp\varphi\subset B_s$. H\"older's inequality and the velocity bound on $B_s$ give
$$
\begin{aligned}
\left|\frac{\nu_n}{2}\int_{\R^3}|Z_n|^2\Delta\varphi\,\dd y\right| &\le\frac{\nu_n}{2}\|\Delta\varphi\|_\infty|B_s|^{\frac{1}{3}}\|Z_n\|_{L^3(B_s)}^2\\
&\le C\nu_n M^{\frac{2}{3}}s^{\frac{5}{3}}\|\Delta\varphi\|_\infty \longrightarrow0.
\end{aligned}
$$
The second term converges to $-E\varphi(0)$. Passing to the weak-* limit on the left gives
$$
-\int_{\R^3}\nabla\varphi\cdot\dd J=-E\varphi(0).
$$
By the definition of the distributional divergence,
$$
\diver J=-E\delta_0 \quad\text{in }\mathcal D'(\R^3).
$$
This completes the proof of part~\textup{(ii)} and hence of Theorem~\ref{thm:limits}.
\end{proof}

\section{Proof of the Euler cancellation lemma}
\label{sec:Euler-cancellation}

\begin{proof}[Proof of Lemma~\ref{lem:Euler-cancellation}]
Set $B=p+\frac{|u|^2}{2}$. We first prove that, for every $\beta\in C^1(\R)$ with $\beta(0)=0$ and $\|\beta'\|_\infty<\infty$,
\begin{equation}\label{eq:renormalized-divergence}
\diver(u\beta(B))=0\qquad\text{in }\mathcal D'(\R^3\setminus\{0\}).
\end{equation}
Fix $0<a<b<\infty$ and set $D=\{x\in\R^3:a<|x|<b\}$ and $s=\frac{2q}{q+1}$. Notice that
$$
\frac{1}{m}+\frac{1}{q}=\frac{1}{s},\qquad \frac{1}{m}+\frac{1}{s}=\frac{2}{m}+\frac{1}{q}=1.
$$
Since $\diver u=0$, the Sobolev product rule and the stationary Euler equation give
$$
\nabla p=-\diver(u\otimes u)=-(u\cdot\nabla)u.
$$
By H\"older's inequality,
$$
\|\nabla p\|_{L^s(D)}\le\|u\|_{L^m(D)}\|\nabla u\|_{L^q(D)},
$$
and similarly,
$$
\left\|\nabla\!\left(\frac{|u|^2}{2}\right)\right\|_{L^s(D)}\le\|u\|_{L^m(D)}\|\nabla u\|_{L^q(D)}.
$$
Consequently, $\nabla B\in L^s(D)$. Moreover, since $p\in L^{\frac{m}{2}}(D)$ and $u\in L^m(D)$, we have ${B\in L^{\frac{m}{2}}(D)}$. As $\frac{m}{2}\ge s$ and $D$ has finite measure, it follows that
$$
B\in W^{1,s}(D)\cap L^{\frac{m}{2}}(D).
$$
The identity $\frac{1}{m}+\frac{1}{s}=1$ ensures that $u\cdot\nabla B\in L^1(D)$. Taking the scalar product of the Euler equation with $u$, we obtain
$$
u\cdot\nabla B=u\cdot\nabla p+u\cdot((u\cdot\nabla)u)=0\qquad\text{almost everywhere in }D.
$$
By the Sobolev chain rule,
$$
\nabla(\beta(B))=\beta'(B)\nabla B\in L^s(D).
$$
Furthermore, since $|\beta(B)|\le\|\beta'\|_\infty|B|$, we have $\beta(B)\in L^{\frac{m}{2}}(D)$. Notice that $m\ge3$, so $u\beta(B)\in L^{\frac{m}{3}}(D)\subset L^1(D)$. Using the relations between the exponents and H\"older's inequality, we obtain
$$
\begin{aligned}
\|\beta(B)\nabla u\|_{L^1(D)}&\le\|\beta(B)\|_{L^{\frac{m}{2}}(D)}\|\nabla u\|_{L^q(D)},\\
\||u|\,|\nabla(\beta(B))|\|_{L^1(D)}&\le\|u\|_{L^m(D)}\|\beta'\|_\infty\|\nabla B\|_{L^s(D)}.
\end{aligned}
$$
Thus, by the Sobolev product rule, $u\beta(B)\in W^{1,1}(D;\R^3)$ and
$$
\diver(u\beta(B))=\beta(B)\diver u+\beta'(B)u\cdot\nabla B=0
$$
almost everywhere in $D$. Since $D$ was arbitrary, this proves \eqref{eq:renormalized-divergence}.

For $\varepsilon>0$, consider the function
$$
\beta_\varepsilon(t)=\frac{t}{1+\varepsilon^2t^2}.
$$
Since $\beta_\varepsilon(0)=0$ and
$$
\beta_\varepsilon'(t)=\frac{1-\varepsilon^2t^2}{(1+\varepsilon^2t^2)^2},\qquad \|\beta_\varepsilon'\|_\infty\le1,
$$
identity \eqref{eq:renormalized-divergence} applies to $\beta_\varepsilon$. Moreover,
\begin{equation}\label{eq:beta-properties}
|\beta_\varepsilon(t)|\le\min\left\{|t|,\frac{1}{2\varepsilon}\right\},\qquad \beta_\varepsilon(t)\longrightarrow t\quad(\varepsilon\downarrow0).
\end{equation}
By the coarea formula, the function
$$
f_\varepsilon(r):=\int_{\partial B_r}\beta_\varepsilon(B)u\cdot n\,\dd\sigma
$$
is defined for almost every $r>0$ and belongs to $L^1_{\loc}(0,\infty)$. Testing \eqref{eq:renormalized-divergence} with $x\mapsto\eta(|x|)$, where $\eta\in C_c^\infty(0,\infty)$, and applying the coarea formula, we obtain
$$
\begin{aligned}
0&=\int_{\R^3\setminus\{0\}}\eta'(|x|)\beta_\varepsilon(B)u\cdot\frac{x}{|x|}\,\dd x\\
&=\int_0^\infty\eta'(r)f_\varepsilon(r)\,\dd r.
\end{aligned}
$$
Hence $f_\varepsilon'=0$ in $\mathcal D'(0,\infty)$, so there exists a constant $c_\varepsilon$ such that $f_\varepsilon(r)=c_\varepsilon$ for almost every $r>0$. Averaging over $(r,2r)$ and applying the coarea formula again, we obtain
$$
c_\varepsilon=\frac{1}{r}\int_r^{2r}f_\varepsilon(\rho)\,\dd\rho=\frac{1}{r}\int_{A_r}\beta_\varepsilon(B)u\cdot\frac{x}{|x|}\,\dd x.
$$
Using \eqref{eq:beta-properties} and H\"older's inequality, we deduce that
$$
\begin{aligned}
|c_\varepsilon|&\le\frac{1}{2\varepsilon r}\int_{A_r}|u|\,\dd x\\
&\le\frac{1}{2\varepsilon r}|A_r|^{1-\frac{1}{m}}\|u\|_{L^m(A_r)}\\
&\le\frac{C}{\varepsilon}r^{\frac{4}{3}}\left(r^{\frac{2}{3}-\frac{3}{m}}\|u\|_{L^m(A_r)}\right).
\end{aligned}
$$
By assumption \eqref{eq:Eulercrit}, the quantity in parentheses is uniformly bounded for $0<r<1$. Letting $r\to 0$ with $\varepsilon>0$ fixed, we obtain $c_\varepsilon=0$. Consequently,
$$
f_\varepsilon(r)=0\qquad\text{for almost every }r>0.
$$
It remains to pass to the limit as $\varepsilon\to 0$. Fix $0<a<b<\infty$ and set ${D=\{x\in\R^3:a<|x|<b\}}$. Since ${Bu\in L^{\frac{m}{3}}(D)\subset L^1(D)}$, the coarea formula gives
$$
f(r):=\int_{\partial B_r}Bu\cdot n\,\dd\sigma\in L^1(a,b).
$$
Moreover,
$$
\begin{aligned}
\|f_\varepsilon-f\|_{L^1(a,b)}&\le\int_a^b\left(\int_{\partial B_r}|\beta_\varepsilon(B)-B||u|\,\dd\sigma\right)\dd r\\
&=\int_D|\beta_\varepsilon(B)-B||u|\,\dd x.
\end{aligned}
$$
By \eqref{eq:beta-properties}, the integrand converges to zero almost everywhere and is bounded by ${2|B||u|\in L^1(D)}$. The dominated convergence theorem therefore gives $f_\varepsilon\to f$ strongly in $L^1(a,b)$. Since $f_\varepsilon=0$ almost everywhere, we conclude that $f=0$ almost everywhere in $(a,b)$.

Since $0<a<b<\infty$ were arbitrary, we obtain
\begin{equation}\label{eq:Euler-cancellation-proof}
\int_{\partial B_r}\left(p+\frac{|u|^2}{2}\right)u\cdot n\,\dd\sigma=0\qquad\text{for almost every }r>0.
\end{equation}
This completes the proof of Lemma~\ref{lem:Euler-cancellation}.
\end{proof}

\section{Proof of Theorem~\ref{thm:velocityvorticity}}
\label{sec:velocityvorticity}
\begin{proof}
We construct a stationary Euler limit $(\zeta,\pi)$ such that, for every $r>0$,
$$
\frac{1}{r}\int_{A_r}\left(\pi+\frac{|\zeta|^2}{2}\right)\zeta\cdot\frac{y}{|y|}\,\dd y=-E.
$$
Lemma~\ref{lem:Euler-cancellation} then gives $E=0$.

We first verify that the hypothesis
$$
\sup_{R\ge R_0}\left(R^{\frac{2}{3}-\frac{3}{m}}\|U\|_{L^m(A_R)}+R^{\frac{5}{3}-\frac{3}{q}}\|\omega\|_{L^q(A_R)}\right)<\infty
$$
gives the uniform bound on $K(R)$ in Theorem~\ref{thm:limits}\textup{(ii)}. For $0<R\le R_0$, $A_R\subset B_{2R_0}$ and $|A_R|=R^3|A|$, so
$$
\begin{aligned}
R^{\frac{2}{3}-\frac{3}{m}}\|U\|_{L^m(A_R)} &\le |A|^{\frac{1}{m}}R^{\frac{2}{3}}\|U\|_{L^\infty(B_{2R_0})},\\
R^{\frac{5}{3}-\frac{3}{q}}\|\omega\|_{L^q(A_R)} &\le |A|^{\frac{1}{q}}R^{\frac{5}{3}}\|\omega\|_{L^\infty(B_{2R_0})}.
\end{aligned}
$$
Together with the hypothesis for $R\ge R_0$, these estimates give
$$
M:=\sup_{R>0}R^{\frac{2}{3}-\frac{3}{m}}\|U\|_{L^m(A_R)}<\infty,\qquad N:=\sup_{R>0}R^{\frac{5}{3}-\frac{3}{q}}\|\omega\|_{L^q(A_R)}<\infty.
$$
For every $R>0$, H\"older's inequality gives
$$
\begin{aligned}
K(R)=\frac{1}{R}\int_{A_R}|U|^3\,\dd x &\le \frac{|A_R|^{1-\frac{3}{m}}}{R}\|U\|_{L^m(A_R)}^3\\
&=|A|^{1-\frac{3}{m}}\left(R^{\frac{2}{3}-\frac{3}{m}}\|U\|_{L^m(A_R)}\right)^3\le C_m M^3.
\end{aligned}
$$
Thus $K(R)$ is uniformly bounded, and Remark~\ref{rem:finite-dirichlet} gives $E<\infty$. With $P$ normalized to vanish at infinity, apply Theorem~\ref{thm:limits}\textup{(ii)} along a sequence $R_n\to\infty$ to
$$
Z_n(y)=R_n^{\frac{2}{3}}U(R_ny),\qquad \Pi_n(y)=R_n^{\frac{4}{3}}P(R_ny).
$$
Along a subsequence,
$$
\begin{aligned}
Z_n&\rightharpoonup\zeta &&\text{in }L^3_{\loc}(\R^3),\\
Z_n\otimes Z_n&\rightharpoonup S &&\text{in }L^{\frac{3}{2}}_{\loc}(\R^3),\\
\Pi_n&\rightharpoonup\pi &&\text{in }L^{\frac{3}{2}}_{\loc}(\R^3).
\end{aligned}
$$
With $\mathcal R=S-\zeta\otimes\zeta$, the fields $(\zeta,\pi,\mathcal R)$ satisfy the stationary Euler--Reynolds system
$$
\diver(\zeta\otimes\zeta+\mathcal R)+\nabla\pi=0,\qquad \diver\zeta=0\quad\text{in }\mathcal D'(\R^3).
$$
The same theorem gives a vector-valued Radon measure $J$ on $\R^3$ such that
$$
\left(\Pi_n+\frac{|Z_n|^2}{2}\right)Z_n\dd y \overset{*}{\rightharpoonup} J\qquad\text{locally on }\R^3
$$
and
$$
\diver J=-E\delta_0\qquad\text{in }\mathcal D'(\R^3).
$$
To identify $\mathcal R$ and $J$ away from the origin, we prove strong convergence of $Z_n$ in $L^3(A_r)$ for each $r>0$.

Changing variables $x=R_ny$ and using $\curl Z_n(y)=R_n^{\frac{5}{3}}\omega(R_ny)$ gives
\begin{equation}\label{eq:scaledbounds}
\begin{aligned}
r^{\frac{2}{3}-\frac{3}{m}}\|Z_n\|_{L^m(A_r)} &=(R_nr)^{\frac{2}{3}-\frac{3}{m}}\|U\|_{L^m(A_{R_nr})}\le M,\\
r^{\frac{5}{3}-\frac{3}{q}}\|\curl Z_n\|_{L^q(A_r)} &=(R_nr)^{\frac{5}{3}-\frac{3}{q}}\|\omega\|_{L^q(A_{R_nr})}\le N.
\end{aligned}
\end{equation}
Since $\displaystyle\Pi_n=\sum_{i,j=1}^3\Riesz_i\Riesz_j(Z_{n,i}Z_{n,j})$ and $Z_n\in L^6(\R^3)$ by Proposition~\ref{prop:bound-K}, Lemma~\ref{lem:criticalpressure} and \eqref{eq:scaledbounds} give
\begin{equation}\label{eq:scaledpressure}
r^{\frac{4}{3}-\frac{6}{m}}\|\Pi_n\|_{L^{\frac{m}{2}}(A_r)}\le C_mM^2.
\end{equation}
Let $A'_r=\{y\in\R^3:\frac{r}{2}<|y|<4r\}$, and choose a smooth cutoff function $\chi_r\in C_c^\infty(A'_r)$ such that $0\le\chi_r\le1$, $\chi_r\equiv1$ on $A_r$ and $|\nabla\chi_r|\le\frac{C}{r}$. The boundedness of the Riesz transforms gives, for every smooth, compactly supported vector field $v$ and every $1<q<\infty$,
$$
\|\nabla v\|_{L^q(\R^3)}\le C_q\bigl(\|\curl v\|_{L^q(\R^3)}+\|\diver v\|_{L^q(\R^3)}\bigr);
$$
see \cite[Chapters~II--III]{Stein}. Applying this to $v=\chi_r Z_n$ and using $\chi_r\equiv1$ on $A_r$ gives
$$
\begin{aligned}
\|\nabla Z_n\|_{L^q(A_r)}
&\le\|\nabla(\chi_r Z_n)\|_{L^q(\R^3)}\\
&\le C_q\bigl(\|\curl(\chi_r Z_n)\|_{L^q(\R^3)}+\|\diver(\chi_r Z_n)\|_{L^q(\R^3)}\bigr).
\end{aligned}
$$
Since $\diver Z_n=0$, we have $\curl(\chi_r Z_n)=\chi_r\curl Z_n+\nabla\chi_r\times Z_n$ and $\diver(\chi_r Z_n)=\nabla\chi_r\cdot Z_n$. Thus
$$
\begin{aligned}
\|\curl(\chi_r Z_n)\|_{L^q(\R^3)}
&\le\|\curl Z_n\|_{L^q(A'_r)}+\frac{C}{r}\|Z_n\|_{L^q(A'_r)},\\
\|\diver(\chi_r Z_n)\|_{L^q(\R^3)}
&\le\frac{C}{r}\|Z_n\|_{L^q(A'_r)}.
\end{aligned}
$$
Combining the estimates gives
$$
\|\nabla Z_n\|_{L^q(A_r)}\le C_q\left(\|\curl Z_n\|_{L^q(A'_r)}+\frac{1}{r}\|Z_n\|_{L^q(A'_r)}\right).
$$
Up to a set of measure zero,
$$
A'_r=A_{\frac{r}{2}}\cup A_r\cup A_{2r}.
$$
By \eqref{eq:scaledbounds} and H\"older's inequality, for every $t>0$, we have
$$
\begin{aligned}
\|\curl Z_n\|_{L^q(A_t)} &\le Nt^{\frac{3}{q}-\frac{5}{3}},\\
\|Z_n\|_{L^q(A_t)} &\le |A_t|^{\frac{1}{q}-\frac{1}{m}}\|Z_n\|_{L^m(A_t)}\le CMt^{\frac{3}{q}-\frac{2}{3}}.
\end{aligned}
$$
Summing over $t\in\{\frac{r}{2},r,2r\}$ gives
$$
\begin{aligned}
\|\curl Z_n\|_{L^q(A'_r)}
&\le \sum_{t\in\{\frac{r}{2},r,2r\}}\|\curl Z_n\|_{L^q(A_t)}
\le C_qNr^{\frac{3}{q}-\frac{5}{3}},\\
\|Z_n\|_{L^q(A'_r)}
&\le \sum_{t\in\{\frac{r}{2},r,2r\}}\|Z_n\|_{L^q(A_t)}
\le C_qMr^{\frac{3}{q}-\frac{2}{3}}.
\end{aligned}
$$
The local div--curl estimate therefore yields
$$
\begin{aligned}
\|\nabla Z_n\|_{L^q(A_r)}
&\le C_q\left(\|\curl Z_n\|_{L^q(A'_r)}+\frac{1}{r}\|Z_n\|_{L^q(A'_r)}\right)\\
&\le C_q(N+M)r^{\frac{3}{q}-\frac{5}{3}}.
\end{aligned}
$$
For each fixed $r>0$, $(Z_n)$ is therefore bounded in $W^{1,q}(A_r)\cap L^m(A_r)$.

Set $D_j=\{y\in\R^3:2^{-j}<|y|<2^j\}$ for $j\ge1$. Each $D_j$ is a finite union of dyadic annuli up to a null set. The estimates bound $Z_n$ in $W^{1,q}(D_j)\cap L^m(D_j)$ and $\Pi_n$ in $L^{\frac{m}{2}}(D_j)$. The compact embedding $W^{1,q}(D_j)\hookrightarrow L^q(D_j)$ \cite[Theorem~9.16]{Brezis} and a diagonal extraction give, for every $j\ge1$,
$$
\begin{aligned}
Z_n&\rightharpoonup\zeta &&\text{in }W^{1,q}(D_j)\text{ and in }L^m(D_j),\\
Z_n&\longrightarrow\zeta &&\text{strongly in }L^q(D_j),\\
\Pi_n&\rightharpoonup\pi &&\text{in }L^{\frac{m}{2}}(D_j).
\end{aligned}
$$
Uniqueness of the distributional limits identifies $\zeta$ and $\pi$. For fixed $r>0$, choose $j$ with $\overline{A_r}\subset D_j$. Since $q<3<m$ and $\frac{1}{q}+\frac{2}{m}=1$, interpolation gives
$$
\|Z_n-\zeta\|_{L^3(A_r)}\le\|Z_n-\zeta\|_{L^q(A_r)}^{\frac{1}{3}}\|Z_n-\zeta\|_{L^m(A_r)}^{\frac{2}{3}}.
$$
Weak lower semicontinuity in $L^m(A_r)$ gives
$$
\|\zeta\|_{L^m(A_r)}\le\liminf_{n\to\infty}\|Z_n\|_{L^m(A_r)}\le Mr^{-\frac{2}{3}+\frac{3}{m}}.
$$
Thus, by the triangle inequality,
$$
\|Z_n-\zeta\|_{L^m(A_r)}\le 2Mr^{-\frac{2}{3}+\frac{3}{m}}.
$$
Strong convergence in $L^q(A_r)$ now gives
$$
\|Z_n-\zeta\|_{L^3(A_r)}\le (2M)^{\frac{2}{3}}r^{-\frac{4}{9}+\frac{2}{m}}\|Z_n-\zeta\|_{L^q(A_r)}^{\frac{1}{3}}\longrightarrow0.
$$
Thus for every $r>0$,
$$
Z_n\longrightarrow\zeta\quad\text{strongly in }L^3(A_r).
$$
H\"older's inequality on $A_r$ gives
\begin{equation}\label{eq:quadratic-strong-on-annuli}
\|Z_n\otimes Z_n-\zeta\otimes\zeta\|_{L^{\frac{3}{2}}(A_r)}\le \bigl(\|Z_n\|_{L^3(A_r)}+\|\zeta\|_{L^3(A_r)}\bigr)\|Z_n-\zeta\|_{L^3(A_r)}\longrightarrow0.
\end{equation}
Since $Z_n\otimes Z_n\rightharpoonup S$ on $A_r$, \eqref{eq:quadratic-strong-on-annuli} gives $S=\zeta\otimes\zeta$ there. Thus $\mathcal R=0$ almost everywhere in $\R^3\setminus\{0\}$, and
$$
\diver(\zeta\otimes\zeta)+\nabla\pi=0,\qquad \diver\zeta=0\quad\text{in }\mathcal D'(\R^3\setminus\{0\}).
$$
By weak lower semicontinuity in \eqref{eq:scaledbounds} and \eqref{eq:scaledpressure},
\begin{equation}\label{eq:Euler-inherited-bounds}
\begin{aligned}
r^{\frac{2}{3}-\frac{3}{m}}\|\zeta\|_{L^m(A_r)}&\le M,\\
r^{\frac{4}{3}-\frac{6}{m}}\|\pi\|_{L^{\frac{m}{2}}(A_r)}&\le C_m M^2.
\end{aligned}
\end{equation}
The stationary Euler pair satisfies
$$
\zeta\in W^{1,q}_{\loc}(\R^3\setminus\{0\})\cap L^m_{\loc}(\R^3\setminus\{0\}),\qquad \pi\in L^{\frac{m}{2}}_{\loc}(\R^3\setminus\{0\}),
$$
and the velocity bound in \eqref{eq:Euler-inherited-bounds} implies \eqref{eq:Eulercrit}. Lemma~\ref{lem:Euler-cancellation} therefore gives, for almost every $\rho>0$,
\begin{equation}\label{eq:Euler-limit-flux}
\int_{\partial B_\rho}\left(\pi+\frac{|\zeta|^2}{2}\right)\zeta\cdot\frac{y}{|y|}\dd\sigma(y)=0.
\end{equation}
To identify $J$ on $A_r$, use H\"older's inequality and strong $L^3(A_r)$ convergence to obtain
$$
\big\||Z_n|^2Z_n-|\zeta|^2\zeta\big\|_{L^1(A_r)}\le C\bigl(\|Z_n\|_{L^3(A_r)}^2+\|\zeta\|_{L^3(A_r)}^2\bigr)\|Z_n-\zeta\|_{L^3(A_r)}\longrightarrow0.
$$
For every $f\in C_c^\infty(A_r;\R^3)$,
$$
\begin{aligned}
\int_{A_r}(\Pi_n Z_n-\pi\zeta)\cdot f\dd y
&=\int_{A_r}\Pi_n(Z_n-\zeta)\cdot f\dd y\\
&\quad+\int_{A_r}(\Pi_n-\pi)\zeta\cdot f\dd y.
\end{aligned}
$$
By H\"older's inequality, the first term satisfies
$$
\left|\int_{A_r}\Pi_n(Z_n-\zeta)\cdot f\dd y\right|\le \|\Pi_n\|_{L^{\frac{3}{2}}(A_r)}\|Z_n-\zeta\|_{L^3(A_r)}\|f\|_{L^\infty(A_r)}\longrightarrow0,
$$
while the second term tends to zero by the weak convergence of $\Pi_n$ in $L^{\frac{3}{2}}(A_r)$, since ${\zeta\cdot f\in L^3(A_r)}$. Combining these limits with the local weak-* convergence
$$
\left(\Pi_n+\frac{|Z_n|^2}{2}\right)Z_n\dd y \overset{*}{\rightharpoonup} J,
$$
we obtain
$$
\begin{aligned}
\int_{A_r}f\cdot\dd J
&=\lim_{n\to\infty}\int_{A_r}\left(\Pi_n+\frac{|Z_n|^2}{2}\right)Z_n\cdot f\dd y\\
&=\int_{A_r}\left(\pi+\frac{|\zeta|^2}{2}\right)\zeta\cdot f\dd y.
\end{aligned}
$$
Let $\chi(y)=\eta(|y|)\in C_c^\infty(B_{2r})$ be a radial cutoff such that $\chi\equiv1$ near $\overline{B_r}$. Since $\nabla\chi$ is supported in $A_r$, the identity $\diver J=-E\delta_0$, the identification of $J$ on $A_r$, and the coarea formula give
$$
\begin{aligned}
E=-\langle\diver J,\chi\rangle
&=\int_{\R^3}\nabla\chi\cdot\dd J\\
&=\int_{A_r}\left(\pi+\frac{|\zeta|^2}{2}\right)\zeta\cdot\frac{y}{|y|}\eta'(|y|)\,\dd y\\
&=\int_r^{2r}\eta'(\rho)\int_{\partial B_\rho}\left(\pi+\frac{|\zeta|^2}{2}\right)\zeta\cdot\frac{y}{|y|}\,\dd\sigma(y)\,\dd\rho\\
&=0,
\end{aligned}
$$
where the last equality follows from \eqref{eq:Euler-limit-flux}. Hence $\nabla U=0$, and since $U$ vanishes at infinity, we conclude that $U\equiv0$.

\end{proof}
\section{Proof of Corollary~\ref{cor:annular-vorticity}}
\label{sec:annular-vorticity}

\begin{proof}[Proof of Corollary~\ref{cor:annular-vorticity}]
By local smoothness and \eqref{eq:annular-vorticity-endpoint}, we immediately obtain
$$
N:=\sup_{R>0}\|\omega\|_{L^{\frac{9}{5}}(A_R)}<\infty.
$$
Thus, by Theorem~\ref{thm:velocityvorticity} with $q=\frac{9}{5}$ and $m=\frac{9}{2}$, it suffices to establish the estimate
$$
\sup_{R>0}\|U\|_{L^{\frac{9}{2}}(A_R)}\le CN.
$$
To this end, we first use the local version of the Biot--Savart law to obtain a pointwise estimate of $U$ in terms of $\omega$. More precisely, by \cite[Theorem~12.5]{RRS}, for every $L>0$,
$$
U(x)=\frac{1}{4\pi}\int_{B_L}\frac{\omega(y)\times(x-y)}{|x-y|^3}\,\dd y+H_L(x),\qquad x\in B_L,
$$
where $H_L$ is harmonic in $B_L$. No, by H\"older's inequality and the definition of $N$, for every $t>0$ we have
$$
\|\omega\|_{L^1(A_t)}
\le |A_t|^{\frac{4}{9}}\|\omega\|_{L^{\frac{9}{5}}(A_t)}
\le CNt^{\frac{4}{3}}.
$$
Consequently, decomposing $B_L$ into dyadic annuli gives
$$
\int_{B_L}|\omega(y)|\,\dd y
=\sum_{k\ge0}\int_{A_{2^{-k-1}L}}|\omega(y)|\,\dd y
\le CN\sum_{k\ge0}(2^{-k-1}L)^{\frac{4}{3}}
\le CNL^{\frac{4}{3}}.
$$
Using the mean value property of $H_L$ and the Biot--Savart representation, for $L>2|x|$ we obtain
$$
\begin{aligned}
|H_L(x)|
&\le\frac{C}{L^3}\int_{B_L}|H_L(z)|\,\dd z\\
&\le\frac{C}{L^3}\int_{B_L}|U(z)|\,\dd z
+\frac{C}{L^3}\int_{B_L}\int_{B_L}
\frac{|\omega(y)|}{|z-y|^2}\,\dd y\,\dd z.
\end{aligned}
$$
By Fubini's theorem and the preceding estimate on $\omega$,
$$
\begin{aligned}
\int_{B_L}\int_{B_L}\frac{|\omega(y)|}{|z-y|^2}\,\dd y\,\dd z
&=\int_{B_L}|\omega(y)|\left(\int_{B_L}\frac{1}{|z-y|^2}\,\dd z\right)\dd y\\
&\le CL\int_{B_L}|\omega(y)|\,\dd y\\
&\le CNL^{\frac{7}{3}}.
\end{aligned}
$$
We thus obtain
$$
|H_L(x)|\le\frac{C}{L^3}\int_{B_L}|U(z)|\,\dd z+CNL^{-\frac{2}{3}}.
$$
Since $U$ is bounded and vanishes at infinity, both terms on the right-hand side tend to zero as $L\to\infty$. Therefore, passing to the limit in the local Biot--Savart estimate, we obtain
$$
|U(x)|\le C\int_{\R^3}\frac{|\omega(y)|}{|x-y|^2}\,\dd y.
$$
We now use this inequality to estimate the $L^{\frac{9}{2}}(A_R)$ norm of $U$. Fix $R>0$ and set $A'_R=\{y\in\R^3:\frac{R}{2}<|y|<4R\}$. For every $x\in A_R$, notice that $|x-y|\ge\frac{R}{2}$ for $y\in B_{\frac{R}{2}}$, while $|x-y|\ge\frac{|y|}{2}$ for $y\in\R^3\setminus B_{4R}$. Thus, decomposing $\R^3$ into these two regions and $A'_R$, we obtain
$$
\begin{aligned}
|U(x)|
&\le\frac{C}{R^2}\int_{B_{\frac{R}{2}}}|\omega(y)|\,\dd y
+C\int_{A'_R}\frac{|\omega(y)|}{|x-y|^2}\,\dd y\\
&\quad+C\int_{\R^3\setminus B_{4R}}\frac{|\omega(y)|}{|y|^2}\,\dd y.
\end{aligned}
$$
The first term is bounded by $CNR^{-\frac{2}{3}}$ by the preceding estimate on the $L^1$ norm of $\omega$ over balls. Similarly, decomposing $\R^3\setminus B_{4R}$ into dyadic annuli, we obtain
$$
\begin{aligned}
\int_{\R^3\setminus B_{4R}}\frac{|\omega(y)|}{|y|^2}\,\dd y
&\le\sum_{k\ge0}(2^{k+2}R)^{-2}\|\omega\|_{L^1(A_{2^{k+2}R})}\\
&\le CN\sum_{k\ge0}(2^{k+2}R)^{-\frac{2}{3}}\\
&\le CNR^{-\frac{2}{3}}.
\end{aligned}
$$
Combining these estimates yields
$$
|U(x)|\le CNR^{-\frac{2}{3}}+C\int_{A'_R}\frac{|\omega(y)|}{|x-y|^2}\,\dd y,\qquad x\in A_R.
$$
Taking the $L^{\frac{9}{2}}(A_R)$ norm and applying the Hardy--Littlewood--Sobolev inequality \cite[Chapter~V]{Stein}, with $\frac{2}{9}=\frac{5}{9}-\frac{1}{3}$, we obtain
$$
\begin{aligned}
\|U\|_{L^{\frac{9}{2}}(A_R)}
&\le CNR^{-\frac{2}{3}}|A_R|^{\frac{2}{9}}
+C\|\omega\|_{L^{\frac{9}{5}}(A'_R)}\\
&\le CN,
\end{aligned}
$$
where the last inequality follows from $|A_R|=R^3|A|$ and the fact that $A'_R=A_{\frac{R}{2}}\cup A_R\cup A_{2R}$ up to a set of measure zero. Since $R>0$ was arbitrary, we conclude that
$$
\sup_{R>0}\|U\|_{L^{\frac{9}{2}}(A_R)}
\le C\sup_{R>0}\|\omega\|_{L^{\frac{9}{5}}(A_R)}<\infty.
$$
The conclusion then follows from Theorem~\ref{thm:velocityvorticity}.
\end{proof}

\section{Proof of Theorem~\ref{thm:angularcriteria}}
\label{sec:angular}
\begin{proof}
We first use Theorem~\ref{thm:limits}\textup{(i)} to obtain a stationary Euler pair $(\zeta,\pi_A)$ on $A$ such that
$$
\int_A\left(\pi_A+\frac{|\zeta|^2}{2}\right)\zeta\cdot\frac{y}{|y|}\,\dd y=-E.
$$
After subtracting a constant from $\pi_A$, we extend the pair to $\R^3\setminus\{0\}$ and apply Lemma~\ref{lem:Euler-cancellation}.

By hypothesis, for some $1<q\le\frac{9}{5}$, $m=2q'$, and a sequence $R_n\to\infty$,
\begin{equation}\label{eq:angular-hypotheses}
\begin{gathered}
\sup_n R_n^{\frac{2}{3}-\frac{3}{m}}\|U\|_{L^m(A_{R_n})}<\infty,
\qquad
\sup_n R_n^{\frac{2}{3}-\frac{3}{q}}\sum_{i<j}\|\Omega_{ij}U\|_{L^q(A_{R_n})}<\infty,\\
R_n^{\frac{2}{3}-\frac{3}{q}}\|\Dilation U\|_{L^q(A_{R_n})}\longrightarrow0.
\end{gathered}
\end{equation}
Here
$$
\Omega_{ij}U=x_i\partial_j U-x_j\partial_i U
\quad(1\le i<j\le3),\qquad
\Dilation U=(x\cdot\nabla)U+\frac{2}{3}U.
$$
Since $m>3$, H\"older's inequality and $|A_{R_n}|=R_n^3|A|$ give
$$
\begin{aligned}
K(R_n)
&=\frac{1}{R_n}\int_{A_{R_n}}|U|^3\,\dd x\\
&\le \frac{|A_{R_n}|^{1-\frac{3}{m}}}{R_n}\|U\|_{L^m(A_{R_n})}^3\\
&=|A|^{1-\frac{3}{m}}
\left(R_n^{\frac{2}{3}-\frac{3}{m}}\|U\|_{L^m(A_{R_n})}\right)^3.
\end{aligned}
$$
The first bound in \eqref{eq:angular-hypotheses} gives $\displaystyle \sup_n K(R_n)<\infty$, and Remark~\ref{rem:finite-dirichlet} gives $E<\infty$. Set $Z_n=Z_{R_n}$, $\Pi_n=\Pi_{R_n}$, $\nu_n=\nu_{R_n}$, and $p_n=\Pi_n-(\Pi_n)_A$. By Theorem~\ref{thm:limits}\textup{(i)}, along a subsequence,
$$
\begin{aligned}
Z_n &\rightharpoonup \zeta &&\text{in }L^3(A),\\
Z_n\otimes Z_n &\rightharpoonup S &&\text{in }L^{\frac{3}{2}}(A),\\
p_n &\rightharpoonup \pi_A &&\text{in }L^{\frac{3}{2}}(A).
\end{aligned}
$$
Here $(\pi_A)_A=0$ and $\mathcal R=S-\zeta\otimes\zeta$ is symmetric and positive semidefinite almost everywhere on $A$. The fields satisfy
$$
\diver(\zeta\otimes\zeta+\mathcal R)+\nabla\pi_A=0,
\qquad
\diver\zeta=0
\quad\text{in }\mathcal D'(A).
$$
The limiting velocity also satisfies
$$
\int_{\partial B_r}\zeta\cdot n\,\dd\sigma=0
\qquad\text{for almost every }r\in(1,2).
$$
For $J_n=(p_n+\frac{|Z_n|^2}{2})Z_n$, along the same subsequence,
$$
J_n\,\dd y\overset{*}{\rightharpoonup}J_A
\qquad\text{on }\overline A,
$$
where $J_A$ is a vector-valued Radon measure. It satisfies $\diver J_A=0$ in $\mathcal D'(A)$ and
\begin{equation}\label{eq:angular-measure-flux}
\int_{\overline A}\psi(|y|)\frac{y}{|y|}\cdot\dd J_A(y)
=-E\int_1^2\psi(r)\,\dd r
\qquad\text{for every }\psi\in C([1,2]).
\end{equation}
To identify $\mathcal R$ and $J_A$, we first prove that $Z_n\to\zeta$ strongly in $L^3(A)$.

Since $\Omega_{ij}$ and $\Dilation$ commute with dilations, changing variables $x=R_ny$ in \eqref{eq:angular-hypotheses} gives
\begin{equation}\label{eq:angular-rescaled-bounds}
\sup_n\|Z_n\|_{L^m(A)}<\infty,\qquad
\sup_n\sum_{i<j}\|\Omega_{ij}Z_n\|_{L^q(A)}<\infty,\qquad
\|\Dilation Z_n\|_{L^q(A)}\longrightarrow0,
\end{equation}
Set $L=y\cdot\nabla$, $\Omega_{ji}=-\Omega_{ij}$ and $\Omega_{ii}=0$. For any smooth scalar function $h$ on $A$,
$$
\sum_{j=1}^3 y_j\Omega_{ij}h
=\sum_{j=1}^3 y_j(y_i\partial_j h-y_j\partial_i h)
=y_iLh-|y|^2\partial_i h.
$$
Thus
$$
\partial_i h=\frac{1}{|y|^2}\left(y_iLh-\sum_{j=1}^3y_j\Omega_{ij}h\right).
$$
Applying this identity to each component of $Z_n$ and using $1<|y|<2$ on $A$ and ${LZ_n=\Dilation Z_n-\frac{2}{3}Z_n}$, we obtain
$$
\begin{aligned}
\|\nabla Z_n\|_{L^q(A)}
&\le C\left(
\|\Dilation Z_n\|_{L^q(A)}
+\|Z_n\|_{L^q(A)}
+\sum_{i<j}\|\Omega_{ij}Z_n\|_{L^q(A)}
\right)\\
&\le C\left(
\|\Dilation Z_n\|_{L^q(A)}
+|A|^{\frac{1}{q}-\frac{1}{m}}\|Z_n\|_{L^m(A)}
+\sum_{i<j}\|\Omega_{ij}Z_n\|_{L^q(A)}
\right),
\end{aligned}
$$
where the last inequality uses $m>q$. Thus \eqref{eq:angular-rescaled-bounds} bounds $(Z_n)$ in $W^{1,q}(A)\cap L^m(A)$.

By weak compactness and the compact embedding $W^{1,q}(A)\hookrightarrow L^q(A)$, a further subsequence converges weakly in $W^{1,q}(A)$ and $L^m(A)$ and strongly in $L^q(A)$. Each limit equals $\zeta$ by convergence in distributions.

Since $\frac{1}{q}+\frac{2}{m}=1$, H\"older's inequality gives
$$
\begin{aligned}
\|Z_n-\zeta\|_{L^3(A)}^3
&=\int_A |Z_n-\zeta|\,|Z_n-\zeta|^2\,\dd y\\
&\le \|Z_n-\zeta\|_{L^q(A)}\|Z_n-\zeta\|_{L^m(A)}^2.
\end{aligned}
$$
The first factor tends to zero and the second is bounded, so $Z_n\to\zeta$ strongly in $L^3(A)$. By H\"older's inequality,
$$
\|Z_n\otimes Z_n-\zeta\otimes\zeta\|_{L^{\frac{3}{2}}(A)}
\le \bigl(\|Z_n\|_{L^3(A)}+\|\zeta\|_{L^3(A)}\bigr)
\|Z_n-\zeta\|_{L^3(A)}
\longrightarrow0.
$$
Since $Z_n\otimes Z_n\rightharpoonup S$, we obtain $S=\zeta\otimes\zeta$ and $\mathcal R=0$ almost everywhere on $A$. Hence, we deduce
$$
\diver(\zeta\otimes\zeta)+\nabla\pi_A=0,
\qquad
\diver\zeta=0
\quad\text{in }\mathcal D'(A).
$$
Moreover, since $\nabla p_n=\nabla\Pi_n$, the equations give
$$
\nabla p_n=\diver(\nu_n\nabla Z_n-Z_n\otimes Z_n),
\qquad
\nabla\pi_A=-\diver(\zeta\otimes\zeta).
$$
Taking the difference gives
$$
\nabla(p_n-\pi_A)=\diver F_n
\quad\text{in }\mathcal D'(A),
\qquad
F_n:=\nu_n\nabla Z_n-Z_n\otimes Z_n+\zeta\otimes\zeta.
$$
Since $(p_n-\pi_A)_A=0$, \eqref{eq:pressure-negative-norm} in Lemma~\ref{lem:pressure} gives
$$
\|p_n-\pi_A\|_{L^{\frac{3}{2}}(A)}
\le C\|\nabla(p_n-\pi_A)\|_{W^{-1,\frac{3}{2}}(A)}
=C\|\diver F_n\|_{W^{-1,\frac{3}{2}}(A)}.
$$
For $\phi\in W^{1,3}_0(A;\R^3)$, H\"older's inequality gives
$$
\left|\langle\diver F_n,\phi\rangle\right|
=\left|\int_A F_n:\nabla\phi\,\dd y\right|
\le \|F_n\|_{L^{\frac{3}{2}}(A)}\|\nabla\phi\|_{L^3(A)}.
$$
Taking the supremum over all such $\phi$ with $\|\phi\|_{W^{1,3}(A)}\le1$ gives
$$
\|\diver F_n\|_{W^{-1,\frac{3}{2}}(A)}
\le \|F_n\|_{L^{\frac{3}{2}}(A)}.
$$
By the definition of $F_n$,
$$
\begin{aligned}
\|p_n-\pi_A\|_{L^{\frac{3}{2}}(A)}
&\le C\left(
\nu_n\|\nabla Z_n\|_{L^{\frac{3}{2}}(A)}
+\|Z_n\otimes Z_n-\zeta\otimes\zeta\|_{L^{\frac{3}{2}}(A)}
\right)\\
&\le C\left(
|A|^{\frac{1}{6}}\nu_n\|\nabla Z_n\|_{L^2(A)}
+\|Z_n\otimes Z_n-\zeta\otimes\zeta\|_{L^{\frac{3}{2}}(A)}
\right),
\end{aligned}
$$
where the last inequality uses H\"older's inequality. The first term tends to zero since
$$
\nu_n\|\nabla Z_n\|_{L^2(A)}
\le R_n^{-\frac{1}{6}}E^{\frac{1}{2}}\longrightarrow0,
$$
and the second tends to zero by the strong convergence of $Z_n\otimes Z_n$. Thus $p_n\to\pi_A$ strongly in $L^{\frac{3}{2}}(A)$.

Taking the trace gives $|Z_n|^2\to|\zeta|^2$ strongly in $L^{\frac{3}{2}}(A)$. Hence
$$
p_n+\frac{|Z_n|^2}{2}
\longrightarrow \pi_A+\frac{|\zeta|^2}{2}
\qquad\text{strongly in }L^{\frac{3}{2}}(A).
$$
Since $Z_n\to\zeta$ strongly in $L^3(A)$, H\"older's inequality now gives
$$
J_n=\left(p_n+\frac{|Z_n|^2}{2}\right)Z_n
\longrightarrow
\left(\pi_A+\frac{|\zeta|^2}{2}\right)\zeta
\qquad\text{strongly in }L^1(A).
$$
Comparing with the weak-* limit on $\overline A$ gives, for every continuous vector field $f$ on $\overline A$,
$$
\int_{\overline A}f\cdot\dd J_A
=\lim_{n\to\infty}\int_A f\cdot J_n\,\dd y
=\int_A\left(\pi_A+\frac{|\zeta|^2}{2}\right)f\cdot\zeta\,\dd y.
$$
Taking $\psi\equiv1$ in \eqref{eq:angular-measure-flux} and applying the coarea formula, we obtain
\begin{equation}\label{eq:angular-retained-flux}
\begin{aligned}
-E
&=\int_{\overline A}\frac{y}{|y|}\cdot\dd J_A(y)\\
&=\int_A\left(\pi_A+\frac{|\zeta|^2}{2}\right)\zeta\cdot\frac{y}{|y|}\,\dd y\\
&=\int_1^2\left(\int_{\partial B_r}
\left(\pi_A+\frac{|\zeta|^2}{2}\right)\zeta\cdot n\,\dd\sigma\right)\dd r.
\end{aligned}
\end{equation}
To apply Lemma~\ref{lem:Euler-cancellation} in \eqref{eq:angular-retained-flux}, we extend the stationary Euler pair from $A$ to $\R^3\setminus\{0\}$ by dilation. For a suitable constant $c$, set $\pi_0=\pi_A-c$. We first prove that for each $\lambda>0$,
$$
\zeta(\lambda y)=\lambda^{-\frac{2}{3}}\zeta(y),
\qquad
\pi_0(\lambda y)=\lambda^{-\frac{4}{3}}\pi_0(y)
$$
for almost every $y$ such that both $y$ and $\lambda y$ belong to $A$.

Since $L=y\cdot\nabla$ and $|y|<2$ on $A$, weak convergence in $W^{1,q}(A)$ gives $LZ_n\rightharpoonup L\zeta$ in $L^q(A)$. Thus
$$
\Dilation Z_n\rightharpoonup L\zeta+\frac{2}{3}\zeta
\qquad\text{in }L^q(A).
$$
By \eqref{eq:angular-rescaled-bounds}, $\Dilation Z_n\to0$ strongly in $L^q(A)$. Hence
\begin{equation}\label{eq:angular-homogeneity}
L\zeta=-\frac{2}{3}\zeta \qquad\text{almost everywhere on }A.
\end{equation}
For the pressure, we aim to prove that
$$
L\pi_0=-\frac{4}{3}\pi_0
\qquad\text{on }A.
$$
Since $\pi_0:=\pi_A-c$ and $Lc=0$, we have
$$
L\pi_0+\frac{4}{3}\pi_0
=\left(L\pi_A+\frac{4}{3}\pi_A\right)-\frac{4}{3}c.
$$
Since $A$ is connected, it suffices to prove that
$$
\nabla\!\left(L\pi_A+\frac{4}{3}\pi_A\right)=0
\qquad\text{in }\mathcal D'(A).
$$
Recall that $\nabla\pi_A=-\diver(\zeta\otimes\zeta)$. The product rule and \eqref{eq:angular-homogeneity} give
$$
L(\zeta\otimes\zeta)
=(L\zeta)\otimes\zeta+\zeta\otimes(L\zeta)
=-\frac{4}{3}\zeta\otimes\zeta.
$$
Since $L\partial_i=\partial_iL-\partial_i$ in distributions, we have
$$
\begin{aligned}
L(\nabla\pi_A)
&=-\diver\!\left(L(\zeta\otimes\zeta)\right)+\diver(\zeta\otimes\zeta)\\
&=\frac{7}{3}\diver(\zeta\otimes\zeta)
=-\frac{7}{3}\nabla\pi_A.
\end{aligned}
$$
It follows that
$$
\nabla(L\pi_A)
=\nabla\pi_A+L(\nabla\pi_A)
=\nabla\pi_A-\frac{7}{3}\nabla\pi_A
=-\frac{4}{3}\nabla\pi_A.
$$
Thus,
$$
\nabla\!\left(L\pi_A+\frac{4}{3}\pi_A\right)=0
\qquad\text{in }\mathcal D'(A).
$$
Since $A$ is connected, $L\pi_A+\frac{4}{3}\pi_A=d$ for some constant $d$. Choosing $c=\frac{3}{4}d$ therefore gives
$$
L\pi_0+\frac{4}{3}\pi_0
=L\pi_A+\frac{4}{3}\pi_A-\frac{4}{3}c
=d-\frac{4}{3}c=0.
$$
Together with \eqref{eq:angular-homogeneity}, this gives
$$
L\zeta=-\frac{2}{3}\zeta,\qquad
L\pi_0=-\frac{4}{3}\pi_0
\qquad\text{in }\mathcal D'(A).
$$
Since $\nabla\pi_0=\nabla\pi_A$, $(\zeta,\pi_0)$ satisfies the stationary Euler equations on $A$.

Now,fix $\lambda>0$ and set $D=\{y\in A:\lambda y\in A\}$. For $t$ between $1$ and $\lambda$, we have $tD\subset A$. Using the identities for $L\zeta$ and $L\pi_0$, we obtain in $\mathcal D'(D)$
$$
\begin{aligned}
\frac{\dd}{\dd t}\left(t^{\frac{2}{3}}\zeta(t\,\cdot)\right)
&=t^{-\frac{1}{3}}\left(L\zeta+\frac{2}{3}\zeta\right)(t\,\cdot)=0,\\
\frac{\dd}{\dd t}\left(t^{\frac{4}{3}}\pi_0(t\,\cdot)\right)
&=t^{\frac{1}{3}}\left(L\pi_0+\frac{4}{3}\pi_0\right)(t\,\cdot)=0.
\end{aligned}
$$
To justify differentiation in $t$, test against $\varphi\in C_c^\infty(D)$ and change variables $x=ty$. Comparing the values at $t=1$ and $t=\lambda$ gives
$$
\zeta(\lambda y)=\lambda^{-\frac{2}{3}}\zeta(y),\qquad
\pi_0(\lambda y)=\lambda^{-\frac{4}{3}}\pi_0(y)
\qquad\text{for almost every }y\in D.
$$
To extend $(\zeta,\pi_0)$ to $\R^3\setminus\{0\}$, consider the countable covering
$$
\R^3\setminus\{0\}=\bigcup_{k\in\mathbb Z}A_{(3/2)^k},
$$
and define on each annulus $A_r$ of the covering
$$
\widetilde\zeta(x)=r^{-\frac{2}{3}}\zeta(x/r),\qquad
\widehat\pi(x)=r^{-\frac{4}{3}}\pi_0(x/r).
$$
For $x\in A_r\cap A_s$, the homogeneity of $\zeta$ and $\pi_0$ gives
$$
s^{-\frac{2}{3}}\zeta(x/s)=r^{-\frac{2}{3}}\zeta(x/r),\qquad
s^{-\frac{4}{3}}\pi_0(x/s)=r^{-\frac{4}{3}}\pi_0(x/r)
$$
for almost every $x\in A_r\cap A_s$. Since the covering is countable, these definitions determine a single pair $(\widetilde\zeta,\widehat\pi)$ up to null sets. 

Let us verify that the extended fields satisfy the stationary Euler equations on $\R^3\setminus\{0\}$. Indeed, since $(\zeta,\pi_0)$ satisfies these equations on $A$, we have on each $A_r$
$$
\begin{aligned}
\diver(\widetilde\zeta\otimes\widetilde\zeta)+\nabla\widehat\pi
&=r^{-\frac{7}{3}}\bigl(\diver(\zeta\otimes\zeta)+\nabla\pi_0\bigr)(\cdot/r)=0,\\
\diver\widetilde\zeta
&=r^{-\frac{5}{3}}(\diver\zeta)(\cdot/r)=0.
\end{aligned}
$$
Thus $(\widetilde\zeta,\widehat\pi)$ is a solution of the stationary Euler equations in $\mathcal D'(\R^3\setminus\{0\})$.

We next verify the regularity required in Lemma~\ref{lem:Euler-cancellation}. Recall that $\zeta\in W^{1,q}(A)\cap L^m(A)$. Since $(\pi_A)_A=0$ and $\nabla\pi_A=-\diver(\zeta\otimes\zeta)$, Lemma~\ref{lem:pressure} gives
$$
\begin{aligned}
\|\pi_A\|_{L^{\frac{m}{2}}(A)}
&\le C\|\nabla\pi_A\|_{W^{-1,\frac{m}{2}}(A)}\\
&\le C\|\zeta\otimes\zeta\|_{L^{\frac{m}{2}}(A)}
=C\|\zeta\|_{L^m(A)}^2.
\end{aligned}
$$
Consequently, $\pi_0=\pi_A-c\in L^{\frac{m}{2}}(A)$. By construction of the extensions, it follows that
$$
\widetilde\zeta\in W^{1,q}_{\loc}(\R^3\setminus\{0\};\R^3)\cap L^m_{\loc}(\R^3\setminus\{0\};\R^3),\qquad
\widehat\pi\in L^{\frac{m}{2}}_{\loc}(\R^3\setminus\{0\}).
$$
Moreover, changing variables $x=ry$, we obtain
$$
r^{\frac{2}{3}-\frac{3}{m}}\|\widetilde\zeta\|_{L^m(A_r)}
=\|\zeta\|_{L^m(A)}
$$
for every $r>0$. In particular,
$$
\sup_{0<r<1}r^{\frac{2}{3}-\frac{3}{m}}\|\widetilde\zeta\|_{L^m(A_r)}<\infty.
$$
Combining the preceding results, we conclude that $(\widetilde\zeta,\widehat\pi)$ satisfies all the hypotheses of Lemma~\ref{lem:Euler-cancellation}. Therefore,
$$
\int_{\partial B_r}\left(\widehat\pi+\frac{|\widetilde\zeta|^2}{2}\right)\widetilde\zeta\cdot n\,\dd\sigma=0
\qquad\text{for almost every }r>0.
$$
Since $\widetilde\zeta=\zeta$ and $\widehat\pi=\pi_A-c$ on $A$, we obtain, for almost every $r\in(1,2)$,
$$
\int_{\partial B_r}\left(\pi_A+\frac{|\zeta|^2}{2}\right)\zeta\cdot n\,\dd\sigma
=c\int_{\partial B_r}\zeta\cdot n\,\dd\sigma=0,
$$
where the last equality follows from Theorem~\ref{thm:limits}\textup{(i)}. Finally, by \eqref{eq:angular-retained-flux} and the coarea formula,
$$
\begin{aligned}
-E
&=\int_A\left(\pi_A+\frac{|\zeta|^2}{2}\right)\zeta\cdot\frac{y}{|y|}\,\dd y\\
&=\int_1^2\int_{\partial B_r}\left(\pi_A+\frac{|\zeta|^2}{2}\right)\zeta\cdot n\,\dd\sigma\,\dd r\\
&=0.
\end{aligned}
$$
Hence $\nabla U=0$, and since $U$ vanishes at infinity, we conclude that $U\equiv0$. This completes the proof of Theorem~\ref{thm:angularcriteria}.
\end{proof}

\section*{Declaration on the use of generative AI}

The author used ChatGPT (OpenAI) to assist with literature searches, manuscript editing, and discussions of mathematical arguments. In particular, the tool helped locate Shvydkoy's paper \cite{Shvydkoy}, extend the range of exponents in Lemma~\ref{lem:Euler-cancellation}, and reformulate Theorem~\ref{thm:angularcriteria}. The author takes full responsibility for the mathematical results, proofs, and references presented in the manuscript.

\appendix

\section{Energy identities and annular estimates}
\label{sec:auxiliary}

Throughout the appendix, $(U,P)$ is a smooth solution of \eqref{eq:NS} satisfying \eqref{eq:basic}. We write $\displaystyle E=\int_{\R^3}|\nabla U|^2\,\dd x$ and use the notation
$$
A=\{y\in\R^3:1<|y|<2\},\qquad A_R=RA,\qquad
K(R)=\frac{1}{R}\int_{A_R}|U|^3\,\dd x.
$$
The rescaled fields are $Z_R(y)=R^{\frac{2}{3}}U(Ry)$ and $\Pi_R(y)=R^{\frac{4}{3}}P(Ry)$, with $\nu_R=R^{-\frac{1}{3}}$.

\subsection{Annular estimates for the velocity}

\begin{proposition}[Growth of $K(R)$]\label{prop:bound-K}
Under \eqref{eq:basic}, $K(R)=o(R^{\frac{1}{2}})$ as $R\to\infty$.
\end{proposition}
\begin{proof}
Since $\nabla U\in L^2(\R^3)$ and $U$ vanishes at infinity, the Sobolev inequality gives $U\in L^6(\R^3)$. By H\"older's inequality,
$$
\frac{K(R)}{R^{\frac{1}{2}}}
=\frac{1}{R^{\frac{3}{2}}}\int_{A_R}|U|^3\,\dd x
\le\frac{|A_R|^{\frac{1}{2}}}{R^{\frac{3}{2}}}\|U\|_{L^6(A_R)}^3
=|A|^{\frac{1}{2}}\|U\|_{L^6(A_R)}^3.
$$
Since $U\in L^6(\R^3)$, the right-hand side tends to zero as $R\to\infty$.
\end{proof}
\subsection{Local energy equality and the limit of the radial averages}

\begin{proposition}[Radial coarea formula]\label{prop:coarea}
For $0<a<b<\infty$ and $g\in L^1(\{a<|y|<b\})$,
$$
\int_{a<|y|<b}g(y)\,\dd y
=\int_a^b\left(\int_{\partial B_r}g(y)\,\dd\sigma(y)\right)\dd r.
$$
The inner integral is defined for almost every $r\in(a,b)$.
\end{proposition}
\begin{proof}
Extend $g$ by zero outside the annulus and apply the coarea formula \cite[Theorem~3.11]{EvansGariepy} with $f(y)=|y|$. Then $|\nabla f(y)|=1$ for $y\neq0$ and $f^{-1}(r)=\partial B_r$ for $r>0$.
\end{proof}

\begin{proposition}[Local energy equality]\label{prop:localenergy}
Set $Q=P+\frac{|U|^2}{2}$ and $\displaystyle\Phi(R)=\int_{\partial B_R}QU\cdot n\,\dd\sigma$, where $n$ is the outward unit normal. For every $R>0$,
$$
\Phi(R)=-\int_{B_R}|\nabla U|^2\,\dd x
+\int_{\partial B_R}\partial_n\!\left(\frac{|U|^2}{2}\right)\,\dd\sigma.
$$
\end{proposition}
\begin{proof}
Taking the scalar product of \eqref{eq:NS} with $U$ gives the pointwise identity in \cite[equation~(2.2)]{ChaeRelative},
$$
\diver(QU)=U\cdot\nabla Q
=\Delta\!\left(\frac{|U|^2}{2}\right)-|\nabla U|^2.
$$
Integrating over $B_R$ and applying the divergence theorem gives the stated identity.
\end{proof}

\begin{proposition}[Averaged limit of $\Phi$]\label{prop:limit}
Under \eqref{eq:NS}--\eqref{eq:basic}, for every $0<a<b<\infty$,
\begin{equation}\label{eq:fluxlimit}
\int_a^b|\Phi(Rr)+E|\,\dd r\longrightarrow0
\qquad(R\to\infty).
\end{equation}
In particular, $\Phi(R\,\cdot)\to-E$ strongly in $L^1(1,2)$.
\end{proposition}
\begin{proof}
For $\rho>0$, Proposition~\ref{prop:localenergy} gives
$$
\Phi(\rho)+E=\int_{|x|>\rho}|\nabla U|^2\,\dd x
+\int_{\partial B_\rho}\partial_n\!\left(\frac{|U|^2}{2}\right)\,\dd\sigma.
$$
Set $D_R=\{aR<|x|<bR\}$. Using $|\partial_n(\frac{|U|^2}{2})|\le|U||\nabla U|$, we change variables $\rho=Rr$ and apply Proposition~\ref{prop:coarea} to obtain
$$
\begin{aligned}
\int_a^b|\Phi(Rr)+E|\,\dd r
&\le (b-a)\int_{|x|>aR}|\nabla U|^2\,\dd x
+\frac{1}{R}\int_{D_R}|U||\nabla U|\,\dd x\\
&\le (b-a)\int_{|x|>aR}|\nabla U|^2\,\dd x
+C_{a,b}\|U\|_{L^6(D_R)}\|\nabla U\|_{L^2(D_R)}.
\end{aligned}
$$
The last inequality uses H\"older's inequality and $|D_R|^{\frac{1}{3}}=C_{a,b}R$. Both terms tend to zero since $U\in L^6(\R^3)$ and $\nabla U\in L^2(\R^3)$.
\end{proof}

\subsection{Pressure modulo its mean on a fixed annulus}

\begin{lemma}[Pressure modulo the annular mean]\label{lem:pressure}
Let $1<s<\infty$, $s'=\frac{s}{s-1}$, and $W^{-1,s}(A)=(W^{1,s'}_0(A))^*$. If $h\in\mathcal D'(A)$ and $\nabla h\in W^{-1,s}(A;\R^3)$, then $h$ is represented by a function in $L^s(A)$ and, with $(h)_A=|A|^{-1}\int_A h\,\dd y$,
\begin{equation}\label{eq:pressure-negative-norm}
\|h-(h)_A\|_{L^s(A)}\le C_s\|\nabla h\|_{W^{-1,s}(A;\R^3)}.
\end{equation}
If $\nabla h=\diver F$ for some $F\in L^s(A;\R^{3\times3})$, the right-hand side is bounded by $C_s\|F\|_{L^s(A)}$. In particular,
\begin{equation}\label{eq:pressurebound}
\|\Pi_R-(\Pi_R)_A\|_{L^{\frac{3}{2}}(A)}
\le C\left(K(R)^{\frac{2}{3}}+R^{-\frac{1}{6}}E^{\frac{1}{2}}\right).
\end{equation}
\end{lemma}\begin{proof}
The general estimate \eqref{eq:pressure-negative-norm} follows from \cite[Theorem~III.5.3]{Galdi}. We only prove \eqref{eq:pressurebound}.

By the rescaled Navier--Stokes equations,
$$
\nabla\Pi_R=\diver(\nu_R\nabla Z_R-Z_R\otimes Z_R).
$$
Applying \eqref{eq:pressure-negative-norm} with $s=\frac{3}{2}$, we obtain
$$
\|\Pi_R-(\Pi_R)_A\|_{L^{\frac{3}{2}}(A)}
\le C\left(\nu_R\|\nabla Z_R\|_{L^{\frac{3}{2}}(A)}+\|Z_R\otimes Z_R\|_{L^{\frac{3}{2}}(A)}\right).
$$
By the definition of $K(R)$,
$$
\|Z_R\otimes Z_R\|_{L^{\frac{3}{2}}(A)}
=\|Z_R\|_{L^3(A)}^2
=K(R)^{\frac{2}{3}}.
$$
On the other hand, by H\"older's inequality and the change of variables $x=Ry$,
$$
\begin{aligned}
\nu_R\|\nabla Z_R\|_{L^{\frac{3}{2}}(A)}
&\le |A|^{\frac{1}{6}}\nu_R\|\nabla Z_R\|_{L^2(A)}\\
&=|A|^{\frac{1}{6}}R^{-\frac{1}{6}}\|\nabla U\|_{L^2(A_R)}\\
&\le CR^{-\frac{1}{6}}E^{\frac{1}{2}}.
\end{aligned}
$$
Combining these estimates gives \eqref{eq:pressurebound}.
\end{proof}

\subsection{Pressure normalization and the sign of the head pressure}

\begin{proposition}[Normalization, representation, and sign]\label{prop:canonical-pressure}
Under \eqref{eq:NS}--\eqref{eq:basic}, $P(x)$ has a finite limit $P_\infty$ as $|x|\to\infty$. After replacing $P$ by $P-P_\infty$,
\begin{equation}\label{eq:canonicalP}
P=\sum_{i,j=1}^3\Riesz_i\Riesz_j(U_iU_j)\in L^3(\R^3),
\qquad \|P\|_{L^3(\R^3)}\le C\|U\|_{L^6(\R^3)}^2,
\end{equation}
where $\Riesz_j$ has Fourier multiplier $-i\xi_j/|\xi|$. With this normalization,
\begin{equation}\label{eq:Qsign}
Q=P+\frac{|U|^2}{2}\le0\qquad\text{in }\R^3.
\end{equation}
\end{proposition}
\begin{proof}
The pressure limit, representation and estimate follow from \cite[Theorem~2.1 and Remark~1.1]{ChaeForced}, taking exponent $6$ in (1.5) since $U\in L^6(\R^3)$ by Proposition~\ref{prop:bound-K}.

For \eqref{eq:Qsign}, $\Delta Q-U\cdot\nabla Q=|\curl U|^2$. The maximum principle gives $\sup_{B_R}Q\le\sup_{\partial B_R}Q$, and the latter tends to zero because $U$ and the normalized $P$ tend to zero at infinity.
\end{proof}

\subsection{Uniform annular estimates for the pressure}

\begin{lemma}[Pressure under critical annular bounds]\label{lem:criticalpressure}
Let $2<m<\infty$. Suppose that $u\in L^6(\R^3;\R^3)$ satisfies
$$
M:=\sup_{r>0}r^{\frac{2}{3}-\frac{3}{m}}\|u\|_{L^m(A_r)}<\infty.
$$
Define
$$
p=\sum_{i,j=1}^3\Riesz_i\Riesz_j(u_i u_j).
$$
Then
\begin{equation}\label{eq:pcrit}
\sup_{r>0}r^{\frac{4}{3}-\frac{6}{m}}\|p\|_{L^{\frac{m}{2}}(A_r)}\le C_mM^2.
\end{equation}
\end{lemma}
\begin{proof}
By the linear case of \cite[Theorem~B, p.~588]{LinLu}, for every Calder\'on--Zygmund operator $T$, we have
$$
\sup_{k\in\mathbb Z}2^{k\alpha}\|Tf\|_{L^s(A_{2^k})}
\le C_{s,\alpha}\sup_{k\in\mathbb Z}2^{k\alpha}\|f\|_{L^s(A_{2^k})},
$$
provided that $1<s<\infty$ and $-\frac{3}{s}<\alpha<3-\frac{3}{s}$. Since every annulus $A_r$ is contained in two consecutive dyadic annuli with comparable radii, the same estimate holds with the supremum over all $r>0$.

Taking $s=\frac{m}{2}$ and $\alpha=\frac{4}{3}-\frac{6}{m}$, we have
$$
-\frac{6}{m}<\frac{4}{3}-\frac{6}{m}<3-\frac{6}{m}.
$$
Thus, applying the preceding estimate to the operators $\Riesz_i\Riesz_j$ and using H\"older's inequality, we obtain
$$
\begin{aligned}
\sup_{r>0}r^{\frac{4}{3}-\frac{6}{m}}\|p\|_{L^{\frac{m}{2}}(A_r)}
&\le C_m\sum_{i,j=1}^3\sup_{r>0}r^{\frac{4}{3}-\frac{6}{m}}\|u_i u_j\|_{L^{\frac{m}{2}}(A_r)}\\
&\le C_m\sup_{r>0}\left(r^{\frac{2}{3}-\frac{3}{m}}\|u\|_{L^m(A_r)}\right)^2\\
&=C_mM^2.
\end{aligned}
$$
This proves \eqref{eq:pcrit}.
\end{proof}

\end{document}